\documentclass[pdflatex,sn-nature]{sn-jnl}
 
\usepackage{graphicx}%
\usepackage{multirow}%
\usepackage{amsmath,amssymb,amsfonts}%
\usepackage{amsthm}%
\usepackage{mathrsfs}%
\usepackage[title]{appendix}%
\usepackage{xcolor}%
\usepackage{textcomp}%
\usepackage{manyfoot}%
\usepackage{booktabs}%
\usepackage{algorithmicx}%
\usepackage{algpseudocode}%
\usepackage{listings}%
\usepackage{comment}
\usepackage{tikz}
\usepackage{relsize}
\usepackage{mathtools}
\usepackage{array}
\usepackage{hhline}
\usetikzlibrary{arrows.meta}

\usepackage{epsfig}
\usepackage{MnSymbol}
\usepackage{float}
\usepackage{hyperref}
\usepackage[ruled,vlined,algosection,linesnumbered]{algorithm2e}
\usepackage{paralist}
\usepackage{color}
\usepackage{multicol}
\usepackage{stmaryrd}

\usepackage{caption}
\usepackage{subcaption}
\usepackage[binary-units=true]{siunitx-v2}
\newcommand{\ud}{\,\mathrm{d}}
\newcommand{\R}{\mathbb{R}}
\newcommand{\N}{\mathbb{N}}

\renewcommand{\vec}{\boldsymbol}

\newcommand*{\ldblbrace}{\{\mskip-5mu\{}
\newcommand*{\rdblbrace}{\}\mskip-5mu\}}
\newcommand{\grd}{\operatorname{grad}_0}
\newcommand{\Grd}{\operatorname{Grad}_0}
\newcommand{\dv}{\operatorname{div}}
\newcommand{\Dv}{\operatorname{Div}}
\newcommand{\dggrd}{\operatorname{grad}_{\operatorname{dg}}}
\newcommand{\dgdiv}{\operatorname{div}_{\operatorname{dg}}}
\newcommand{\dgGrd}{\operatorname{Grad}_{\operatorname{dg}}}
\newcommand{\dgDiv}{\operatorname{Div}_{\operatorname{dg}}}

\numberwithin{equation}{section}
\numberwithin{figure}{section}
\numberwithin{table}{section}

\newtheorem{defi}{Definition}[section]

\newtheorem{lem}[defi]{Lemma}
\newtheorem{rem}[defi]{Remark}

\newtheorem{prob}[defi]{Problem}

\newcommand{\MB}[1]{{}{\color{blue} #1}{}} 

\begin{document}
	
\title{
Numerical study of discontinuous Galerkin approximations to dynamic poroelasticity in first-order form
}

\author*[1]{\fnm{Pavel} \sur{Shamko}}\email{shamkop@hsu-hh.de}
\author[1]{\fnm{Markus} \sur{Bause}}

\affil[1]{\orgdiv{Helmut Schmidt University}, \orgname{Faculty of Mechanical and Civil Engineering}, \orgaddress{\street{Holstenhofweg 85}, \postcode{22045} \city{Hamburg}, \country{Germany}}}


\date{}
			
\abstract{We study the numerical approximation of the dynamic Biot poroelasticity system modeling fluid flow in deformable porous media. The second-order Biot model in displacement-pressure formulation is rewritten as a first-order in space and time evolutionary problem by introducing the auxiliary variables of velocity, stress and fluid flux. The key ingredient and innovation of this work is the development and numerical study of discontinuous Galerkin finite element methods of arbitrary polynomial order in space for the first-order system. On the discrete level, the mathematical structure of the first-order continuous system is preserved. This strengthens physical realism of simulations, in particular for complex and heterogeneous media. The global algebraic problem is solved slab-wise. The resulting monolithic linear systems are solved by GMRES iterations, that are preconditioned by a geometric multigrid method, tailored to the block structure of the first-order formulation. Numerical benchmarks confirm the expected convergence rates, demonstrate the robust solver performance and show the accuracy and efficiency of the space-time discretization and multigrid preconditioned solution strategy for the first-order form of Biot's model.}

\keywords{Poroelasticity, dynamic Biot model,  first-order form, structure preservation, space-time finite element approximation, geometric multigrid method, GMRES iterations, computational efficiency}

\maketitle

\section{Introduction}
\label{Sec:Introduction}

\subsection{Mathematical model}

Stimulated by recent research on the numerical approximation of the acoustic wave equation in first-order pressure-velocity form \cite{EGC07,DFWZ19,EW19,SAB26}, and on numerical models for dynamic wave propagation in saturated porous media \cite{MF24} we study the simulation of the dynamic Biot poroelasticity system rewritten in first-order evolutionary form. For this, discontinuous Galerkin methods are applied for the discretization in space and time. In \cite{DFWZ19,EW19}, the numerical approach is built upon the framework of first-order Friedrichs systems \cite{EGC07}. Here, we exploit an abstract theory for first-order evolutionary problems \cite{P09} that offers analogies to the theory of Friedrichs systems, but also differs from it in several respects. 

In the common second-order displacement-pressure form, the dynamic Biot system modeling the propagation of poroelastic waves reads as    
\begin{subequations}
    \label{Eq:Biot}
    \begin{alignat}{3}
        \label{Eq:Biot_1}
        \rho \partial_t^2 \vec u - \nabla \cdot (\vec C \vec \varepsilon (\vec u)) + \alpha \vec \nabla p & = \rho \vec f\,, && \quad \text{in } \; \Omega  \times (0,T]\,,\\[1ex]
        \label{Eq:Biot_2}
        c_0\partial_t p + \alpha \nabla \cdot \partial_t \vec u  -  \nabla \cdot (\vec K \nabla p)  & = g\,, && \quad \text{in } \; \Omega \times (0,T],\\
        \label{Eq:HPS_3}
        \vec u (0) = \vec u_0\,, \quad \partial_t \vec u (0) = \vec u_1\,, \quad p(0) & = p_0\,, && \quad \text{in } \; \Omega\times \{0\} \,,\\[1ex]
        \label{Eq:HPS_4}
        \vec u & = \vec u_D\,, && \quad \text{on } \; \Gamma_{\vec u}^{D} \times (0,T]\,,\\[1ex]
        \label{Eq:HPS_5}
        -(\vec C\vec \varepsilon(\vec u) - \alpha p\vec E) \vec n  & = \vec \eta_{\sigma}\,,  && \quad \text{on } \; \Gamma_{\vec u}^{{N}} \times (0,T]\,,\\[1ex]
        \label{Eq:HPS_6}
        p & = p_D\,, && \quad \text{on } \; \Gamma_p^{{D}} \times (0,T]\,,\\[1ex]
        \label{Eq:HPS_7}
        - \vec K \nabla p \cdot \vec n  & = \eta_p\,, && \quad \text{on } \; \Gamma_p^{{N}} \times (0,T]\,.
    \end{alignat}
\end{subequations}
In \eqref{Eq:Biot}, $\Omega \subset \R^d$, with $d\in \{2,3\}$, is an open bounded Lipschitz domain with outer unit normal vector $\vec n$ to the boundary $\partial \Omega$ and $T>0$ is the final time point. We let $\partial \Omega = {\Gamma_{\vec u}^{D}} \cup {\Gamma_{\vec u}^{N}}$ and $\partial \Omega = {\Gamma_{p}^{D}}\cup {\Gamma_{p}^{N}}$ with closed portions $\Gamma_{\vec u}^{D}$ and $\Gamma_{p}^{D}$ of non-zero measure. Important applications of the model \eqref{Eq:Biot}, that is studied as a prototype system, arise in poroelasticity; cf.~\cite{S00} and \cite{B41,B55,B72}. In poroelasticity, the system \eqref{Eq:Biot} is referred to as the dynamic Biot model. The system \eqref{Eq:Biot} is used to describe flow of a slightly compressible viscous fluid through a deformable porous matrix. The small deformations of the matrix are described by the Navier equations of linear elasticity, and the diffusive fluid flow is described by Duhamel’s equation. The unknowns are the effective solid phase displacement $\vec u$ and the effective fluid pressure $p$. The quantity $\vec \varepsilon (\vec u):= (\nabla \vec u + (\nabla \vec u)^\top)/2$ denotes the symmetrized gradient or strain tensor. Further, $\rho$ is the effective mass density, $\vec C$ is Gassmann’s fourth order effective elasticity tensor, $\alpha$ is Biot’s pressure-storage coupling tensor, $c_0$ is the specific storage coefficient and $\vec K$ is the permeability field. For brevity, the positive quantities $\rho>0$, $\alpha>0$ and $c_0 >0$ as well as the tensors $\vec C$ and $\vec K$ are assumed to be constant in time, symmetric and positive definite, 
\begin{subequations}
\label{Eq:PosDef}
\begin{alignat}{2}
\label{Eq:PosDefC}
\exists k_0>0 \; \forall  \vec \xi = \vec \xi^\top \in \R^{d,d}:  &\quad \sum_{i,j,k,l=1}^d \xi_{ij} C_{ijkl} \xi_{kl} \geq k_0 \sum_{j,k=1}^d |\xi_{jk}|^2\,,\\[1ex]
\label{Eq:PosDefK}
 \exists k_1>0 \; \forall \vec \xi \in \R^d:  & \quad \sum_{i,j,=1}^d \xi_{i} K_{ij} \xi_{j} \geq k_1 \sum_{i=1}^d |\xi_{i}|^2\,.
\end{alignat}
\end{subequations}

A common technique for discretizing second-order wave equations like \eqref{Eq:Biot_1}, is to introduce the velocity variable $\vec v = \partial_t \vec u$ as an additional unknown; cf., e.g., \cite{KM04,ABBM20}. This approach transforms \eqref{Eq:Biot_1} and \eqref{Eq:Biot_2} into a system of three coupled equations of first-order in time, while maintaining the second order spatial differential operators in the strong form of the system \cite{ABMS23}. Discretization schemes for first-order in time differential equations then become feasible. In this work, we consider using a first-order formulation of the Biot system in either variables, space and time, by defining additional unknowns. This approach provides appreciable advantages: It preserves the natural coupling between the variables and lets the abstract theory for evolutionary problems that is developed in \cite{P09,PMcG11,STW22} become feasible on the continuous level, as well as on the discrete level after the variational discretization in space and time by finite element techniques of arbitrary polynomial order. Moreover, as we will illustrate, the first-order form supports robust and efficient numerical solution techniques while retaining the physical interpretation of the system. 

To recover \eqref{Eq:Biot} in first-order form, we define the set of additional variables
\begin{equation}
    \label{Eq:variables}
                \vec v\coloneqq \partial_t \vec u, \quad 
                \vec \sigma \coloneqq \vec C \vec \varepsilon(\vec u), \quad 
                \vec q \coloneqq -\vec K \nabla p + \alpha \vec v,
\end{equation}
and obtain following system of equations:
\begin{subequations}
\label{Eq:biot1}
    \begin{alignat}{3}
        \rho \partial_t \vec v - \Dv \vec \sigma + \alpha^2 \vec K \vec v - \alpha \vec K^{-1} \vec q &= \rho \vec f, && \quad \text{in } \; \Omega  \times (0,T]\,,\\
        \vec S \partial_t\vec \sigma - \Grd \vec v &= \vec 0,  && \quad \text{in } \; \Omega  \times (0,T]\,,\\
        c_0\partial_t p +\dv \vec q &=g, && \quad \text{in } \; \Omega  \times (0,T]\,,\\
        \grd p -\alpha \vec K^{-1}v + \vec K^{-1}q &= \vec 0,  && \quad \text{in } \; \Omega  \times (0,T]\,,\\
        \vec v(0)=\vec v_0, \quad \vec \sigma(0)=\vec \sigma_0, \quad p(0)=p_0, \quad \vec q(0)&=\vec q_0, && \quad \text{in } \; \Omega \times \{0\}, \\
        \vec v &= \vec v_D,  && \quad \text{on } \; \Gamma_v^D  \times (0,T]\,, \\
        -\vec \sigma \cdot \vec n &= \vec t_{\vec \sigma}, && \quad \text{on } \; \Gamma_v^N  \times (0,T]\,, \\
        p&=p_D, && \quad \text{on } \; \Gamma_p^D  \times (0,T]\,, \\
        - \vec q \cdot \vec n &= \vec t_{\vec q},  && \quad \text{on } \; \Gamma_p^N  \times (0,T]\,.
    \end{alignat}
\end{subequations}
The variable $\vec \sigma$ denotes the symmetric stress tensor of the material, $\vec S$ is the compliance tensor defined by the inverse strain-stress relation $\vec \varepsilon = \vec S \vec \sigma$, and $\vec q$ physically represents some flux through the material. Thus, solving the mixed formulation \eqref{Eq:biot1} instead of \eqref{Eq:Biot}, yields two further physically relevant quantities. In operator form, we then get for the vector of unknowns $\vec U=(\vec v, \vec \sigma, p, \vec q)^\top$ the evolutionary problem
\begin{equation}
\label{Eq:Evol}
(\partial_t \vec M_0 + \vec M_1 + \vec A)\vec U = \vec F\,,
\end{equation}
with 
\begin{subequations}
\begin{alignat}{3}
    \vec M_0 & \coloneqq \begin{pmatrix}
                    \rho \vec I & \vec 0 &  0 & \vec 0\\
                    \vec 0 & \vec S &  0 & \vec 0\\
                    \vec 0 & \vec 0 & c_0 & \vec 0\\
                    \vec 0 & \vec 0 & 0 & \vec 0
                \end{pmatrix}\,, & 
    \vec M_1 &\coloneqq  \begin{pmatrix}
                    \alpha^2\vec K & \vec 0 & 0 & -\alpha\vec K^{-1} \\
                    \vec 0 & \vec 0 & 0 & \vec 0 \\
                    \vec 0 & \vec 0 & 0 & \vec 0 \\
                    -\alpha \vec K^{-1} & \vec 0 & 0 & \vec K^{-1}
                    \end{pmatrix}, \\
    \label{Eq:DefA}                
    \vec A & \coloneqq \begin{pmatrix}
                        \vec 0 & -\Dv & 0 & \vec 0 \\
                        -\text{Grad}_0 & \vec 0 & 0 & \vec 0 \\
                        \vec 0 & \vec 0 & 0 & \dv \\
                        \vec 0 & \vec 0 & \text{grad}_0 & \vec 0
                    \end{pmatrix}\,, & 
    \vec F & \coloneqq \begin{pmatrix}
                        \rho \vec f\\
                        \vec 0\\
                        g\\
                        \vec 0
                    \end{pmatrix}\,.
    \end{alignat}
\end{subequations}
Here, $\vec M_0$ and $\vec M_1$ are bounded and self-adjoint linear operators, while $\vec A$ is a skew-selfadjoint operator. Well-posedness of \eqref{Eq:Evol} in an exponentially weighted Bochner space is ensured by an abstract theory for first-order evolutionary problems; cf.\ \cite{BFA25,P09,PMcG11,STW22}. Even though there is no explicit initial condition implemented in this theory, this lack can be overcome by weakening the attainment of the initial value cf.\ \cite[Subsec.~9.4]{STW22}. Further, in \eqref{Eq:biot1} nonhomogeneous boundary conditions of Dirichlet and Neumann type are prescribed for the variables. This is done for the sake of physical realism. We refer to \cite[Subsec.~12.3]{STW22} for the application of nonhomogeneous boundary conditions within the abstract theory for first-order evolutionary problems. 

We note that the concept of introducing auxiliary variables and recasting a second-order equation in first-order system is well-known from mixed finite element methods \cite{BBF13}, for instance, in modeling porous media flow \cite{MSA94}. In the literature, further three-field or multi-field reformulations for the dynamic Biot system \eqref{Eq:Biot} or its quasi-stationary counterpart, that is obtained by neglecting the second-order acceleration term  $\rho \partial_t^2 \boldsymbol{u}$ in \eqref{Eq:Biot_1}, have been investigated, e.g., in \cite{KLO25,KR18,KLLS21,LMW17,PW07}. All these formulations aim at enhancing the physical realism and reliability of numerical simulations, in particular, for complex heterogenous media. Also, the feasibility of local mass conservation of schemes \cite{KLLS21,HK18} and the construction of tailored parameter-robust preconditioners for the arising algebraic systems of the discretizations \cite{LMW17,L23} have been addressed for multi-field formulations. 

Finally, we briefly mention the family of numerical schemes to \eqref{Eq:Biot} that are based on operator splitting techniques. Whereas a monolithic approach is developed here, splitting schemes reduce the solution of the discrete in time counterpart of \eqref{Eq:Biot} to an iteration between two properly defined subproblems of fluid flow and mechanical deformation, such that convergence of the iteration is ensured. For the design and analysis of such splitting schemes, we refer to, e.g., \cite{BRK17,SBKNR19} and the references therein. Since splitting schemes are not in the scope of interest in this work, we do not discuss them further.     %

\subsection{Space-time finite element methods and geometric multigrid preconditioner}
In the past decade, space-time finite element methods have been studied intensively for the numerical simulation of partial differential equations (cf., e.g., \cite{DVHB23,DF15,FetAl21,LS19,S21}) and applied to numerous applications of physics (cf., e.g., \cite{AB23,ABMS23,DVHB23,HST13,HST14,HetAl04,KLO25,LS19,LNS19,S15,SZ22}). They offer appreciable advantages like the natural discretization of coupled and nonlinear systems (cf., e.g., \cite{AB23,BetAl21,HST13,HetAl04}), the construction of tailored families of schemes of arbitrary order \cite{DVHB23,HST13,HST14} and the design of a posteriori error control mechanisms along with space time adaptive mesh refinement \cite{BGR10,BetAl25,BB23,CetAl20,SY18}. The discretization can be based on unstructured 3D/4D space-time finite element meshes \cite{DVHB23,SY18} or tensor-product finite element meshes \cite{AB23}, depending on the software data structure. For our computations, we use the deal.II finite element library \cite{AetAl24} and tensor-product meshes. Further, holistic in time or slabwise approaches become feasible. In the first one, the discrete solution is computed simultaneously for all time subintervals, whereas in the second one a sequential time-marching approach is generated by choosing a test basis in time that is supported on the subintervals. In particular, for solutions with complex structure that demand for high spatial and temporal resolution and if three space dimensions are involved, holistic approaches lead to extremely large algebraic systems of equations. Such approaches do not become feasible without large high performance computing systems and highly efficient preconditioners. The design of such preconditioners for space-time finite element methods continues to remain under investigation; cf., e.g., \cite{AB23,ABMS23,GN16,S21,SY18,SY18_3}. Here we use a slabwise approach. However, for the first-order system \eqref{Eq:biot1} this still leads to large complex algebraic systems. To solve them, we use GMRES iterations \cite{S03} that are preconditioned by a geometric multigrid method \cite{H85} that is tailored to the spatial discretization of \eqref{Eq:biot1}. Geometric multigrid methods have been considered strongly in the literature, in particular for algebraic systems arising from the discretization of elliptic or saddle point problems; cf., e.g., \cite{H85,HST14,GRSWW15_2,HKXZ16,O12}. Special focus has been put on the construction of efficient and robust smoother and parallel performance properties; cf., e.g., \cite{GRSWW15,GHJRW16,J16,JT00,M06}. Alternative concepts for constructing preconditioners to the (quasi-stationary) Biot system can be found, e.g., in \cite{HK20,L23,LMW17}.     

Here, we apply a space-time discretization by discontinuous Galerkin methods of arbitrary order to \eqref{Eq:biot1}. For an error analysis of this approach we refer to \cite{BFA25}. The discretization preserves the mathematical properties of the continuous system \eqref{Eq:biot1}. Using a nonconforming approach in space, instead of a $\boldsymbol{H}(\operatorname{div};\Omega)$ conforming approximation of the variables $\boldsymbol{\sigma}$ and $\boldsymbol{q}$, is motivated by enhancing computational and parallel performance properties of the implementation. For this, discontinuous elements offer advantages over $\boldsymbol{H}(\operatorname{div};\Omega)$ conforming type element types with a more involved construction of finite element bases. In time, discontinuous Galerkin methods are strongly A-stable and well-suited for poroelasticity \cite{ABMS23}, in particular if discontinuities in material parameters or boundary conditions are involved. For higher order piecewise polynomial degrees, numerical computations show that the loss of energy of solutions to second-order hyperbolic (wave) equations is not limiting their application. We use a single $V$-cycle Geometric MultiGrid (GMG) preconditioning step for each GMRES iteration; cf.\ \cite{GRSWW15}. For the smoothing iterations on the multigrid levels, we choose a slabwise local Vanka smoother \cite{AB23,ABMS23,M06,V86} for spatial patches. The local Vanka system is successively assembled patchwise from all  spatial finite elements sharing a common grid node and for all interpolation points in time of the subinterval. The patchwise construction principle is due to the interelement couplings arising from the jump terms of the discontinuous Galerkin discretization in space. The standard case, where the slabwise Vanka system is built on elements only, instead of the larger patches, has shown to be insufficient here. This observation is already known from Taylor--Hood finite element discretizations of the Stokes system with a continuous pressure approximation in space. In our numerical studies we illustrate the convergence properties of the discretization (cf.\ \cite{BFA25}), analyze carefully the efficiency and robustness of the algebraic solver and demonstrate the performance properties of the discontinuous Galerkin approximation to the first-order multi-field formulation \eqref{Eq:biot1} also for heterogeneous media, that are of special interest in practice. A comparative study of solver statistics for the first-order approach and a conforming discretization of the two-field formulation \eqref{Eq:Biot} (cf.~\cite{ABMS23}) is included further.

\subsection{Outline of the work}

In Section~\ref{Sec:Notation}, basic notation is introduced. In Section~\ref{Sec:Disc} our space-time discontinuous Galerkin discretization of \eqref{Eq:biot1} is summarized. The algebraic solver and geometric multigrid preconditioner for the resulting slabwise system are proposed in Section~\ref{Sec:AlgSol}. In Section~\ref{Sec:NumExp}, the conducted numerical investigations and studies of the performance properties of the overall approach are presented. Finally, in Section~\ref{Sec:SumOut} we summarize this work and give an outlook on work for the future.   

\section{Notation}
\label{Sec:Notation}

\subsection{Function spaces and quadrature formula}

Throughout this work, standard notation is employed. We denote by $H^1(\Omega)$ the Sobolev space of functions in $L^2(\Omega)$ whose weak first derivatives belong to $L^2(\Omega)$.
For vector-valued functions, the corresponding spaces are written in boldface notation. By $\langle\cdot,\cdot\rangle_{L^2(S)}$ we denote the standard $L^2(S)$ inner product over a domain $S$. In the particular case $S=\Omega$, we simply write $\langle\cdot,\cdot\rangle$. The associated Sobolev norms are denoted by
\begin{equation}
|\cdot|
:=
|\cdot|_{L^2},
\qquad
|\cdot|_1
:=
|\cdot|_{H^1}.
\end{equation}
For convenience, we introduce the abbreviations
\begin{equation}
Q:=L^2(\Omega),
\qquad
\vec V:=\big(H^1(\Omega)\big)^d.
\end{equation}
For a Banach space $B$, we denote by $L^2(0,T;B)$ the Bochner space of $B$-valued functions equipped with its natural norm. For a subinterval $J\subseteq[0,T]$, we similarly write $L^2(J;B)$. For the time discretization, let the interval $I:=(0,T]$
be decomposed into subintervals $I_n=(t_{n-1},t_n]$. The local time-step size is defined by $\tau_n=t_n-t_{n-1}$,
and we set $\tau:=\max_{1\leq n\leq N}\tau_n$.
The collection $\mathcal M_\tau:={I_1,\ldots,I_N}$
is referred to as the time mesh.
For a Banach space $B$ and any $k\in \N_0$, we let 
\begin{equation} 
\label{Def:Pk} 
\mathbb P_k(I_n;B) := \bigg\{w_\tau \,: \, I_n \to B \,, \; w_\tau(t) = \sum_{j=0}^k W^j t^j \; \forall t\in I_n\,, \; W^j \in B\; \forall j \bigg\}\,. 
\end{equation}
For $k\in \N_0$, we define the space of piecewise polynomial functions in time with values in $B$ by 
\begin{equation} 
\label{Eq:DefYk} 
Z_\tau^{k} (B) := \left\{w_\tau: \overline I \rightarrow B \mid w_\tau{}_{|I_n} \in \mathbb P_{k}(I_n;B)\; \forall I_n\in \mathcal{M}_\tau,\, w_\tau(0)\in B \right\}. 
\end{equation}
For a function $w:\overline I\rightarrow B$ that is piecewise sufficiently smooth with respect to the time mesh $\mathcal M_\tau$, we define the right- and left-sided limits at the time nodes by
\begin{align*}
\label{Eq}
w^+(t_n)
:=
\lim_{t\to t_n+0}w(t),
\qquad n<N, \\
w^-(t_n)
:=
\lim_{t\to t_n-0}w(t),
\qquad n>0.
\end{align*}
For the evaluation of temporal integrals in the discrete formulation, we employ a modified $(k+1)$-point right-sided Gauss--Radau quadrature rule on each time interval $I_n$. It is defined by
\begin{equation}
\label{Eq:GR}
Q_n[w]
:=
\tau_n
\sum_{\mu=1}^{k+1}
\hat\omega_\mu
w(t_{n,\mu})
\approx
\int_{I_n}
w(t),dt,
\end{equation}
where $t_{n,\mu}=T_n(\hat t_\mu)$ denotes the quadrature points on $I_n$ and $T_n(\hat t):=t_{n-1} + \tau_n\cdot\hat t$ the affine mapping from $\hat I=(0,1]$ onto $I_n$, whereby $\hat t_\mu$ and $\hat\omega_\mu$ denote the standard right-sided Gauss--Radau quadrature nodes and weights on $\hat I$ with $\hat t_{k+1}=1$. The quadrature rule is exact for all $w\in\mathbb P_{2k}(I_n;\mathbb R)$. For the application of the quadrature rule \eqref{Eq:GR}, we refer to Remark~\ref{Rem:Schm}.

For the spatial discretization, let $\mathcal T_h=\{K\}$ denote a conforming and shape-regular decomposition of $\Omega$ into quadrilateral or hexahedral elements with mesh size $\operatorname{diam}(K)$. For any $r\in \mathbb{N}_0$, we define the space of broken polynomial functions approximating $L^2(\Omega)$ by 
\begin{equation} 
\label{Eq:Qh} 
Y_h^r := \{ v_h \in L^2(\Omega) \; | \; w_{h}{}_{|K}\in W_r(K) \;\; \forall \; K \in \mathcal{T}_l\}\,,
\end{equation}
where $W_r(K)$ are the mapped versions of the polynomial spaces $\mathbb Q_r$ on the cell $K$. Finally, the solution space for the spatial discretization is defined by the product of discontinuous spaces
\begin{equation} 
\label{Eq:Hh}
\vec H_h = (Y_h^r)^d \times \big((Y_h^r)^{d\times d} \cap L^2(\Omega)_{\text{sym}}^{d\times d} \big) \times Y_h^r \times (Y_h^r)^d\,.
\end{equation}
Here, $L^2(\Omega)_{\text{sym}}^{d\times d}$ denotes the $L^2$-space of symmetric tensors.  

\subsection{Gradient and divergence on broken function spaces}

Here we recall further definitions and auxiliaries that are needed for the construction of the approximation scheme. For the discontinuous Galerkin approach we have to define counterparts of the divergence and gradient operator that are well-defined for acting on the broken function space \eqref{Eq:Hh}. For this, we need the following notation for faces of the triangulation.
\begin{defi}
    Let $\mathcal{T}_h$ be a trxiangulation of $\Omega \in \mathbb{R}^d$ into cells $K$. We denote by $\mathcal{E}_h=\mathcal{E}_h^i \cup \mathcal{E}_h^\partial$ the set of all faces of the triangulation $\mathcal{T}_h$, where 
    \begin{itemize}
    \item $\mathcal{E}_h^i$ is the set of all interior faces, each shared by two adjacent cells $K^+$ and $K^-$,
    \item $\mathcal{E}_h^\partial$ is the set of all boundary faces,
    \item $\mathcal{E}_h^D \subset \mathcal{E}_h^\partial$ is the set of the faces on the Dirichlet boundary $\Gamma_p^D$, and 
    \item $\mathcal{E}_h^N \subset \mathcal{E}_h^\partial$ is the set of the faces on the Neumann boundary $\Gamma_p^N$.
    \end{itemize}
    On a face $e\in \mathcal E_h$ we let 
    \begin{itemize}
    \item $\vec n_e$ denote the unit normal vector on $e\in \mathcal{E}_h$ pointing from $K^-$ into $K^+$,
    \item $\ldblbrace w \rdblbrace_e \coloneqq  (w^{+}+ w^{-})/2$ be the average of a function on $e$, and 
    \item $\llbracket w \rrbracket_e \coloneqq  w^{+} -  w^{-}$ be the jump of a function on $e$.
\end{itemize}
\end{defi}

\begin{lem}
\label{lem:jumps}
    For either $(u_h, \vec v_h)\in Y_h^r \times (Y_h^r)^d$ or $(u_h, \vec v_h)\in (Y_h^r)^d \times (Y_h^r)_{sym}^{d\times d}$ there holds that
    \begin{equation}
        \sum_{K\in\mathcal T_h}\langle u_h, \vec v_h\cdot n_K\rangle_{\partial K} = \sum_{e\in\mathcal E_h^i}(\langle \ldblbrace u_h \rdblbrace, \llbracket \vec{v}_h \rrbracket \cdot \vec{n}_e \rangle_{e} + \langle \llbracket u_h \rrbracket, 
    \ldblbrace \vec{v}_h\rdblbrace  \cdot \vec{n}_e \rangle_{e}) + \sum_{e\in\mathcal E_h^\partial}\langle u_h, \vec v_h \cdot \vec n_e\rangle_e
    \end{equation}   
\end{lem}

Next, we define DG versions of the gradient and divergence operator; cf.~\cite{BFA25}.
 \begin{defi}[DG derivatives]
 \label{Def:divgrdDG}
 Let $x_h \in Y_h^{r}$, $\vec{y}_h \in (Y_h^r)^d$ and $\vec{z}_h \in (Y_h^r)_{\text{sym}}^{d\times d}$. We put
\begin{subequations}
\label{Eq:DG}
\begin{align}
\begin{aligned}
\dgdiv: (Y_h^r)^d \to (Y_h^r)^\ast, \quad
\langle \dgdiv \vec{y}_h  , x_h\rangle 
& \coloneqq \langle \operatorname{div}_h \vec{y}_h, x_h \rangle - \sum_{e\in \mathcal E_h^i} 
    \langle \llbracket \vec{y}_h \rrbracket \cdot \vec{n}_e , 
    \ldblbrace x_h \rdblbrace \rangle_{e}  \\
&
    - \sum_{e\in \mathcal E_h^D} 
    \langle \vec{y}_h \cdot \vec{n}_e , x_h \rangle_{e} \,, \quad \forall  x_h \in Y_h^{r}\,, \\[1ex]
\end{aligned}\\
\begin{aligned}
\label{eq:dggrd}
\dggrd: Y_h^r \to {\big((Y_h^r)^{d}\big)}^\ast, \quad
\langle \dggrd x_h , \vec{y}_h\rangle 
& \coloneqq  \langle \operatorname{grad}_h x_h, \vec{y}_h \rangle  - \sum_{e\in \mathcal E_h^i} 
    \langle \llbracket x_h \rrbracket, 
    \ldblbrace \vec{y}_h\rdblbrace  \cdot \vec{n}_e \rangle_{e}  \\
&   - \sum_{e\in \mathcal E_h^D} 
    \langle x_h ,  \vec{y}_h   \cdot \vec{n}_e \rangle_{e} \,, \quad \forall \vec{y}_h \in (Y_h^r)^d\,, \\[1ex]
\end{aligned}\\
\begin{aligned}
\dgDiv: (Y_h^r)^{d} \to (Y_h^r)^\ast, \quad
\langle \dgDiv \vec{z}_h , \vec y_h\rangle 
& \coloneqq  \langle \operatorname{Div}_h \vec{z}_h, \vec y_h \rangle - \sum_{e\in \mathcal E_h^i} 
    \langle \llbracket \vec{z}_h \rrbracket \cdot \vec{n}_e , 
    \ldblbrace \vec y_h \rdblbrace \rangle_{e}\\
&
    - \sum_{e\in \mathcal E_h^D} 
    \langle \vec{z}_h \cdot \vec{n}_e , \vec y_h \rangle_{e} \,, \forall \vec{y}_h \in (Y_h^r)^d\,, \\[1ex]
\end{aligned}\\
\begin{aligned}
\dgGrd: (Y_h^r)^d \to {\big((Y_h^r)^{d\times d}\big)}^\ast, \quad
\langle \dgGrd \vec y_h , \vec{z}_h\rangle 
& \coloneqq \langle \operatorname{Grad}_h \vec y_h, \vec{z}_h \rangle - \sum_{e\in \mathcal E_h^i} 
    \langle \llbracket \vec y_h \rrbracket, 
    \ldblbrace \vec{z}_h\rdblbrace  \cdot \vec{n}_e \rangle_{e}  \\
& - \sum_{e\in \mathcal E_h^D} 
    \langle \vec y_h ,  \vec{z}_h   \cdot \vec{n}_e \rangle_{e} \,, \quad \forall \vec{z}_h \in (Y_h^r)_{\text{sym}}^{d\times d}\,. 
\end{aligned}
\end{align}
\end{subequations}
Here, $\operatorname{grad}_h$ is the broken gradient, $\operatorname{Grad}_h$ the broken symmetric gradient, $\operatorname{div}_h$ and $\operatorname{Div}_h$ the broken divergence operator.
\end{defi}

These operators are linked to each other by identities that are given ion the following lemma. 
\begin{lem}
    \label{Lem:skew-pert}
    For all $x_h \in Y_h^{r}$, $\vec{y}_h \in (Y_h^r)^d$ and $\vec{z}_h \in (Y_h^r)_{\text{sym}}^{d\times d}$ there holds that
    \begin{align}
        \langle \dggrd x_h, \vec y_h \rangle = - \langle x_h, \dgdiv \vec y_h \rangle - \sum_{e\in\mathcal{E}_h^D} \langle x_h, \vec y_h \cdot \vec n_e \rangle_e + \sum_{e\in\mathcal E_h^N} \langle x_h, \vec y_h \cdot \vec n_e \rangle_e, \\
         \langle \dgGrd \vec y_h, \vec z_h \rangle = - \langle \vec y_h, \dgDiv \vec z_h \rangle - \sum_{e\in\mathcal{E}_h^\partial} \langle \vec y_h, \vec z_h \cdot \vec n_e \rangle_e + \sum_{e\in\mathcal E_h^N} \langle \vec y_h, \vec z_h \cdot \vec n_e \rangle_e.
    \end{align}
    \begin{proof}
        We only proof the first equation, as the second follows analoguously. By applying partial integration on \eqref{eq:dggrd} and making use of Lemma \ref{lem:jumps}, we obtain that 
        \begin{align*}
            \langle \dggrd x_h, \vec y_h\rangle &= \sum_{K\in \mathcal T_h} \langle x_h, \vec y_h \cdot \vec n_e \rangle_K - \langle x_h, \operatorname{div}_h \vec y_h\rangle - \sum_{e\in \mathcal E_h^i} \langle \llbracket x_h \rrbracket\ldblbrace \vec{y}_h\rdblbrace  \cdot \vec{n}_e \rangle_{e} - \sum_{e\in \mathcal E_h^D} \langle x_h ,  \vec{y}_h   \cdot \vec{n}_e \rangle_{e} \\
            &= -\langle x_h, \operatorname{div}_h \vec y_h \rangle + \sum_{e\in\mathcal E_h^i} \langle \llbracket \vec{y}_h \rrbracket \cdot \vec{n}_e , 
    \ldblbrace x_h \rdblbrace \rangle_{e} + \sum_{e\in\mathcal E_h^N}\langle x_h, \vec y_h \cdot \vec n_e \rangle_e \\
            &= -\langle x_h, \dgdiv \vec y_h\rangle -  \sum_{e\in\mathcal{E}_h^D} \langle x_h, \vec y_h \cdot \vec n_e \rangle_e + \sum_{e\in\mathcal E_h^N} \langle x_h, \vec y_h \cdot \vec n_e \rangle_e.
        \end{align*}
    \end{proof}
\end{lem}

Now, we are in a position to define the discrete counterpart of the skew-selfadjoint differential operator $\vec A$ in \eqref{Eq:DefA}. Recalling \eqref{Eq:DG}, we have the following. 
\begin{defi}
The operator $\vec A_{\text{DG}} : \vec H_h \rightarrow \vec H_h$ is defined by
    \begin{equation}
    \vec A \approx \vec A_{\text{DG}}:= \begin{pmatrix}
                        \vec 0 & -\dgDiv & 0 & \vec 0 \\
                        -\dgGrd & \vec 0 & 0 & \vec 0 \\ 
                        \vec 0 & \vec 0 & 0 & \dgdiv \\
                        \vec 0 & \vec 0 & \dggrd & \vec 0
                    \end{pmatrix}.
\end{equation}
\end{defi} 

We note the following. 
\begin{rem}
\label{Rem:Schm}
    From Lemma \ref{Lem:skew-pert} it follows that the operator $\vec A_{\text{DG}}$ is perturbed from being skew-selfadjoint. Precisely, there holds that
    \begin{align*}
        \langle \vec A_{\text{DG}}\vec U_h, \vec U_h\rangle &= 
        -\langle \dgDiv \vec U_h^{(2)}, \vec U_h^{(1)} \rangle - \langle \dgGrd \vec U_h^{(1)}, \vec U_h^{(2)} \rangle + \langle \dgdiv \vec U_h^{(4)}, U_h^{(3)} \rangle + \langle \dgGrd U_h^{(3)}, \vec U_h^{(4)} \rangle \\[1ex]
        &=\sum_{e\in\Gamma_h^D} \big(\langle \vec U_h^{(1)}, \vec U_h^{(2)}\cdot \vec n_e\rangle_e - \langle U_h^{(3)}, \vec U_h^{(4)}\cdot \vec n_e\rangle_e\big) - \sum_{e\in\Gamma_h^N} \big(\langle \vec U_h^{(1)}, \vec U_h^{(2)}\cdot \vec n_e\rangle_e - \langle U_h^{(3)}, \vec U_h^{(4)}\cdot \vec n_e\rangle_e \big)\,.
    \end{align*}
\end{rem}
To preserve the skew-selfadjointness of the discrete scheme, that is exploited in an essential way in the proof of well-posedness and error estimates, this perturbation has to be equilibrated without altering the solution of the discrete problem. This is done now in the fully discrete form \eqref{Eq:FullDisc1} by adding additional terms. 


\section{Space-time finite element approximation}
\label{Sec:Disc}

For the discretization of \eqref{Eq:Evol}, we employ discontinuous Galerkin methods dG($k$) of arbitrary polynomial order $k$ (cf.\ \cite{T06}) for the discretization of the time variable and discontinuous finite elements \eqref{Eq:Hh} for the approximation of the space variables. Then, we consider solving the following fully discrete problem. 
\begin{prob}
\label{Prob:FDP}
Let $(0,T]= \bigcup_{n=1}^N I_n$ and $I_n:=(t_{n-1},t_n]$. Find $\vec U_{\tau,h} \in Z_{\tau}^k(\vec H_h)\coloneq  \{\vec w_\tau \in L^2 ({I};\vec H_h) \mid \vec w_\tau{}_{|I_n} \in \mathbb P_{k}(I_n;\vec H_h)\}$ such that
		\begin{equation}
            \label{Eq:FullDisc1}
			\begin{aligned}
				& Q_n[(\partial_t \vec M_0 + \vec M_1 +  \vec A_{\text{DG}})\vec U_{\tau,h},\vec V_{\tau,h}]  + Q_n[ J_\partial(\vec U_{\tau,h},\vec V_{\tau,h})\\[0.5ex]
				& \quad +J_\gamma(\vec U_{\tau,h},\vec V_{\tau,h})] + \langle \vec M_0 \lsem \vec U_{\tau,h} \rsem_{n-1}, \vec  V_{\tau,h}^{n-1,+}\rangle_{\vec H}= Q_n[\vec F,\vec V_{\tau,h}] + D_\partial(\vec V_{\tau,h}) + N_\partial(\vec V_{\tau,h})  \,,
			\end{aligned}
		\end{equation}
	for all $\vec V_{\tau,h} \in Z_\tau^k(\vec H_h)$, $n\in \{1,\ldots,N\}$, where we let
	\begin{subequations}
        \begin{align}
            \lsem \vec U_{\tau,h} \rsem_{n-1} & := \vec U_{\tau,h}|_{I_n}(t_{n-1}) - \lim_{t \rightarrow t_{n-1}} \vec U_{\tau,h}|_{I_{n-1}}(t), \\ 
			J_\partial(\vec U_{\tau,h},\vec V_{\tau,h}) & := - \sum_{e\in \mathcal E_h^D} \langle  \vec U_{\tau,h}^{(2)} \cdot \vec n_e, \vec V_{\tau,h}^{(1)} \rangle_e +  \sum_{e\in \mathcal E_h^D} \langle \vec U_{\tau,h}^{(4)}\cdot \vec n_e,  V_{\tau,h}^{(3)}  \rangle_e \\
            & \quad + \sum_{e\in \mathcal E_h^N} \langle  \vec U_{\tau,h}^{(2)} \cdot \vec n_e, \vec V_{\tau,h}^{(1)} \rangle_e -  \sum_{e\in \mathcal E_h^N} \langle \vec U_{\tau,h}^{(4)}\cdot \vec n_e,  V_{\tau,h}^{(3)}  \rangle_e \,, \\[-0.5ex]
			J_\gamma(\vec U_{\tau,h},\vec V_{\tau,h}) & := \sum_{e\in \mathcal \Gamma_v^D}  \frac{\gamma_1}{h_e} \langle \vec U_{\tau,h}^{(1)}, \vec V_{\tau,h}^{(1)}\rangle_e + \sum_{e\in \mathcal \Gamma_p^D} \frac{\gamma_2}{h_e} \langle U_{\tau,h}^{(3)}, V_{\tau,h}^{(3)} \rangle_e \,, \\
            D_\partial(\vec V_{\tau,h}) & := \sum_{e\in\Gamma_v^D}\langle\vec v_D, \vec V_{\tau,h}^{(1)}\rangle_e + \sum_{e\in\Gamma_p^D}\langle\vec p_D, V_{\tau,h}^{(3)}\rangle_e, \\
            N_\partial(\vec V_{\tau,h}) & := \sum_{e\in\Gamma_v^N}\langle\vec t_{\vec \sigma}, \vec V_{\tau,h}^{(1)}\rangle_e - \sum_{e\in\Gamma_p^N}\langle\vec t_{\vec q}, \vec V_{\tau,h}^{(3)}\rangle_e,
        \end{align}
	\end{subequations}
along with the initial condition $\vec U_{\tau,h}(\vec x, 0) = \vec U_{0,h}$ for given $\vec U_{0,h} \in \vec H_h$.
\end{prob}

We note the following. 
\begin{rem}
    \begin{itemize}
        \item The contribution $J_\gamma$ and $D_\partial$ implement the Dirichlet boundary conditions in the weak form \cite{B02,F78,N71} as prescribing them directly is not possible when using discontinuous finite elements in space. The penalty parameters $\gamma_i$ for $i\in \{1,2\}$ need to be chosen sufficiently large \cite{MA21}.
        \item The first two terms in $J_\partial$ recover the skew-selfadjointness of the discrete operator $\vec A_{\text{DG}}$; cf.~\cite{BFA25}. The third and fourth part of the term implement the Neumann boundary conditions on $N_\partial$.
        \item In \cite{BFA25} (cf.\ also \cite{FTW19}), the numerical scheme and its error analysis use an exponentially weighted counterpart of the quadrature formula \eqref{Eq:GR}. Thereby, the quadrature follows the analysis of the continuous problem in exponentially weighted Bochner spaces. The exponential weighting in time is applied since the evolutionary problem is studied on the whole inifinite time axis. In applications that are of interest in practice, sharp bounds or numbers for the exponential weights are not available. Moreover, our numerical experiments (cf.\ Section~\ref{Sec:NumExp}) indicate that putting the weights to the identity yields convergence of the expected theroretical order \cite{BFA25} on finite time intervals. Therefore, for the sake of convenience in the implementation we drop the exponential weights and apply the standard Gauss--Radau quadrature formula.       
        \item For the proof of well-posedness of the variational problem \eqref{Eq:FullDisc1} under Dirichlet boundary conditions and usage of an exponentially weighted Gauss--Radau quadrature formula, we refer to \cite{BFA25}.
    \end{itemize}
\end{rem}

We use a temporal test basis that is supported on the subintervals $I_n$; cf., e.g., \cite{AB23,HST13}. Then, a time marching process is obtained. In that, we assume that the trajectories $\vec v_{ \tau,h}$, $\vec \sigma_{\tau,h}$, $p_{ \tau,h}$ and $\vec q_{\tau,h}$ have been computed before for all $t\in [0,t_{n-1}]$, starting with approximations  $\vec u_{\tau,h}(t_0) :=\vec u_{0,h}$, $\vec v_{\tau,h}(t_0) :=\vec u_{1,h}$ and $p_{\tau,h}(t_0) := p_{0,h}$ of the initial values $\vec u_0$, $\vec v_0$ and $p_{0,h}$. Then, we consider solving the following local problem on $I_n$.

\begin{prob}
\label{Prob:FullDisc}
For given initial data $(\vec v_h^{n-1}, \vec \sigma_h^{n-1}, p_h^{n-1}, \vec q_h^{n-1}) = (\vec v_{\tau,h}, \vec \sigma_{\tau,h}, p_{\tau,h}, \vec q_{\tau,h})(t_{n-1}) \in \vec H_h$, find $(\vec v_{\tau,h}, \vec \sigma_{\tau,h}, p_{\tau,h}, \vec q_{\tau,h})\in \mathbb{P}_k(I_n,\vec H_h)$ so that for any $(\vec \phi_{\tau,h}, \vec \chi_{\tau,h}, \psi_{\tau,h}, \vec \zeta_{\tau,h})\in \mathbb{P}_k(I_n,\vec H_h)$
\begin{subequations}
\label{Eq:FullDisc}
    \begin{alignat}{2}
        &\begin{aligned}
        Q_n \big[\langle \rho\partial_t \vec v_{\tau,h}, \vec \phi_{\tau,h}\rangle - D(\vec \sigma_{t,h}, \vec \phi_{\tau,h}) + A_\gamma(\vec v_{\tau,h}, \vec \phi_{\tau,h}) - \langle\alpha\vec K^{-1}\vec q_{\tau,h}, \vec \phi_{\tau,h}\rangle \big] \\ 
        + \langle \rho \vec v^+_{\tau,h}(t_{n-1}),  \vec \phi_{\tau,h}^+(t_{n-1})\rangle = Q_n[F_\gamma(\vec \phi_{\tau,h})] + \langle \rho\vec v_h^{n-1}, \vec \phi_{\tau,h}^+(t_{n-1})\rangle, \\
        \end{aligned}\\
        &\begin{aligned}
        Q_n \big[\langle \vec S \partial_t \vec \sigma_{\tau,h}, \chi_{\tau,h} \rangle_\nu + D(\vec \chi_{\tau,h}, \vec v_{\tau,h})] \big] + \langle \vec S \vec \sigma^+_{\tau,h}(t_{n-1}),  \vec \chi_{\tau,h}^+(t_{n-1})\rangle = \langle \vec S \vec \sigma_h^{n-1}, \vec \chi_{\tau,h}^+(t_{n-1})\rangle, \\
        \end{aligned}\\
        &\begin{aligned}
        Q_n \big[\langle c_0 \partial_t p_{\tau,h}, \psi_{\tau,h} \rangle + d(\vec q_{\tau,h}, \psi_{\tau,h}) + a_\gamma(p, \psi) \big] + \langle c_0 p^+_{\tau,h}(t_{n-1}),  \psi_{\tau,h}^+(t_{n-1})\rangle \\ = Q_n [G_\gamma(\psi_{\tau,h})] + \langle c_0 p_h^{n-1},  \psi_{\tau,h}^+(t_{n-1})\rangle, \\
        \end{aligned} \\
        &\begin{aligned}
        Q_n \big[-d(\vec \zeta_{\tau,h}, p_{\tau,h}) - \langle\alpha\vec K^{-1}\vec v_{\tau,h}, \vec \zeta_{\tau,h}\rangle + \langle \vec K^{-1} \vec q_{\tau,h}, \vec \zeta_{\tau,h} \rangle] = \vec 0,
        &\end{aligned}
    \end{alignat}
\end{subequations}
where the abbreviating terms are given by
\begin{subequations}
    \label{Eq:Def}
    \begin{alignat}{2}
    D(\vec \sigma, \vec \omega) &:= \langle \Dv_h \vec \sigma, \vec \omega \rangle_\nu - \sum_{e\in \mathcal{E}_h^i}\langle\lsem \vec \sigma \rsem \cdot \vec n_e, \ldblbrace \vec \omega \rdblbrace \rangle_e -\sum_{e\in\Gamma_h^D} \langle \vec \sigma \cdot \vec n_e, \vec \omega \rangle_e + \sum_{e\in\Gamma_h^N}\langle \vec \sigma \cdot \vec n_e, \vec \omega \rangle_e, \\
    d(\vec v, w) &:= \langle \dv_h \vec \sigma, w \rangle_\nu - \sum_{e\in \mathcal{E}_h^i}\langle\lsem \vec v \rsem \cdot \vec n_e, \ldblbrace \omega \rdblbrace \rangle_e -\sum_{e\in\Gamma_h^D} \langle \vec v \cdot \vec n_e, w \rangle_e + \sum_{e\in\Gamma_h^N} \langle \vec v \cdot \vec n_e, w \rangle_e, \\
    A_\gamma(\vec v, \vec \omega) &:= \langle\alpha^2\vec K \vec v, \vec \omega \rangle + \sum_{e\in\Gamma_v^D}\dfrac{\gamma}{h}\langle \vec v, \vec \omega \rangle_e, \\
    a_\gamma(u, w) &:= \sum_{e\in\Gamma_p^D}\dfrac{\gamma}{h}\langle u, \omega \rangle_e, \\
    F_\gamma(\vec \phi) &:= \langle \rho \vec f, \vec v \rangle + \sum_{e\in \Gamma_v^D} \dfrac{\gamma}{h} \langle \vec v_D, \vec \phi \rangle -\sum_{e\in \Gamma_v^N}\langle \vec t_{\vec \sigma}, \vec \phi \rangle , \\
    G_\gamma(\psi) &:= \langle g, \psi \rangle + \sum_{e\in \Gamma_p^D} \dfrac{\gamma}{h} \langle \vec p_D, \vec \phi \rangle +\sum_{e\in \Gamma_p^N}\langle \vec t_{\vec q}, \vec \phi \rangle.
\end{alignat}
\end{subequations}
\end{prob}


For the penalization Nitsche's method, we choose in \eqref{Eq:Def} the algorithmic parameters $\gamma_1$, and $\gamma_2$ as 
\begin{align*}
	\gamma_1 = 5\cdot 10^4  \cdot r \cdot (r+1) \quad \text{and} \quad 
	\gamma_2 =  \frac{1}{2} \cdot r \cdot (r-1)\,,
\end{align*}
where $r$ is the polynomial degree of the finite element space for the displacement variable. The trajectories defined by Problem \ref{Prob:FullDisc}, for $n = 1,\ldots,N$, satisfy that $(\vec v_{\tau,h},\vec \sigma_{\tau,h}, p_{\tau,h}, \vec q_{\tau,h})\in \vec H_h$ for all $t\in I$. 

\section{Algebraic formulation and GMG-preconditioned GMRES solver}
\label{Sec:AlgSol}

On the algebraic level, the variational problem \eqref{Eq:FullDisc} leads to linear systems of equations with complex block structure, in particular if higher order (piecewise) polynomial degrees $k$ for the approximation of the temporal variable are involved. This demands for a robust and efficient linear solver, in particular in the three-dimensional case $\Omega \subset \R^3$. For solving \eqref{Eq:FullDisc} we consider using flexible GMRES iterations \cite{S03} that are preconditioned by a $V$-cycle geometric multigrid method (GMG) based on a local Vanka smoother. In \cite{AB22}, the combined GMG--GMRES approach is further embedded in a Newton iteration for solving space-time finite element discretizations of the Navier--Stokes system. Thus, nonlinear extensions of the prototype model \eqref{Eq:Evol} are expected to become feasible by our approach as well. 

To derive the algebraic form of \eqref{Eq:FullDisc}, the discrete functions $\vec v_{\tau,h}$, $\vec \sigma_{\tau,h}$, $p_{\tau,h}$ and $\vec q_{\tau,h}$ are represented in a Lagrangian basis $\{\chi_{n,m}\}_{m=1}^{k+1}\subset \mathbb P_k(I_n;\R)$ with respect to the $k+1$ Gauss--Radau quadrature points of $I_n$, such that 
\begin{subequations}
\label{Eq:TimeExp}
\begin{alignat}{2}
	\vec v_{\tau,h}{}_{|I_n}(\vec x,t) & = \sum_{m=1}^{k+1} \vec v_{n,m}(\vec x) \theta_{n,m}(t)\,, \quad \vec \sigma_{\tau,h}{}_{|I_n}(\vec x,t) = \sum_{m=1}^{k+1} \vec \sigma_{n,m}(\vec x) \theta_{n,m}(t)\,, \\[1ex]  p_{\tau,h}{}_{|I_n}(\vec x,t) & = \sum_{m=1}^{k+1} p_{n,m}(\vec x) \theta_{n,m}(t)\,, \quad \vec q_{\tau,h}|_{I_n}(\vec x,t)=\sum_{m=1}^{k+1}\vec q_{n,m}(\vec x)\theta_{n,m}(t)
\end{alignat}
\end{subequations}
The resulting coefficient functions $(\vec v_{n,m},\vec \sigma_{n,m},p_{n,m}, \vec q_{n,m})\in \vec H_h$, for $m=1,\ldots,k+1$, are developed in terms of their respective finite element basis. Since we have chosen a discontinuous Galerkin approach for all variables, the basis for each variable from $\vec  Y_h^r$, $(\vec Y_h^r)^d$ and $(\vec Y_h^r)^{d\times d}_{\text{sym}}$ are closely related by
\begin{align*}
    \vec  Y_h^r = \operatorname{span}\{\psi_1,\ldots,\psi_R\}, \quad (\vec Y_h^r)^d=\operatorname{span}\Bigg\{\begin{pmatrix} \psi_1 \\ \vdots \\ 0 \end{pmatrix}, \ldots,  \begin{pmatrix} \psi_R \\ \vdots \\ 0 \end{pmatrix}, \ldots, \begin{pmatrix} 0 \\ \vdots \\ \psi_1 \end{pmatrix}, \ldots, \begin{pmatrix} 0 \\ \vdots \\ \psi_R \end{pmatrix}\Bigg\}, \\
\end{align*}
and $(\vec Y_h^r)^{d\times d}_{\text{sym}} \equiv (\vec Y_h^r)^{((d^2 + d)/2)}$.
Letting $\vec Y_h^r= \operatorname{span}\{\psi_1,\ldots,\psi_R \}$, \; $(\vec Y_h^r)^d= \operatorname{span}\{\vec \phi_1,\ldots,\vec \phi_{d\cdot R} \}$ and $(\vec Y_h^r)_{\text{sym}}^{d\times d}=\operatorname{span}\{\vec \chi_1,\ldots,\vec \chi_{(d^2 + d)/2 \cdot R} \}$, we get that 
\begin{equation}
\begin{aligned}
	\label{Eq:SpaceExp}
	\vec v_{n,m}(\vec x) &= \sum_{r=1}^{d\cdot R} v^{(r)}_{n,m} \vec \phi_r(\vec x)\,, \;\;
	\vec \sigma_{n,m}(\vec x) = \sum_{r=1}^{((d^2 + d)/2) \cdot R}  \sigma^{(r)}_{n,m} \vec \chi_r(\vec x), \\
    p_{n,m}(\vec x) &= \sum_{r=1}^R p^{(r)}_{n,m}\,  \psi_r(\vec x)\,, \;\;
    \vec q_{n,m}(\vec x) = \sum_{r=1}^{d \cdot R}  q^{(r)}_{n,m} \vec \phi_r(\vec x).
\end{aligned}
\end{equation}
For the coefficients of the expansions in \eqref{Eq:SpaceExp} and  we define the subvectors 
\begin{subequations}
\label{Eq:SpaceExp2}
\begin{alignat}{2}
\vec V_{n,m} & = \big(v^{(1)}_{n,m},\ldots,v^{(R)}_{n,m} \big)^\top\,, \;\; &&\vec \Sigma_{n,m}=  \big(\sigma^{(1)}_{n,m},\ldots,\sigma^{(R)}_{n,m} \big)^\top, \\[1ex] 
\vec P_{n,m} & =  \big(p^{(1)}_{n,m},\ldots,p^{(S)}_{n,m} \big)^\top\,, 
&&\vec Q_{n,m} =(q_{n,m}^{(1)},\ldots,q_{n,m}^{(S)})^\top,
\end{alignat}
\end{subequations}
of the degrees of freedom for all Gauss--Radau quadrature points $m=1,\ldots,k+1$ and the global solution vector on $I_n$ by
\begin{equation}
\label{Eq:DefXn}
\vec X_n^\top = ((\vec {V}_{n,0})^\top, \ldots, (\vec {V}_{n,k})^\top, (\vec {\Sigma}_{n,0}), \ldots, (\vec {\Sigma}_{n,k})^\top, (\vec {P}_{n,0}), \ldots, (\vec {P}_{n,k})^\top, (\vec {Q}_{n,0}), \ldots, (\vec {Q}_{n,k})^\top).
\end{equation}
We note that $\vec X_n$ comprises the (spatial) degrees of freedom for all $(k+1)$ Gauss--Radau nodes, representing the Lagrange interpolation points in time of the subinterval $I_n$. The approximations at these time points will be computed simultaneously. Substituting \eqref{Eq:TimeExp} and \eqref{Eq:SpaceExp} into \eqref{Eq:FullDisc} and choosing the test basis $\{\chi_{n,m}\vec \psi_r,\chi_{n,m}\vec \psi_r,\chi_{n,m}\xi_s\}$, for $m=1,\ldots,k+1$, $r=1,\ldots, R$ and $s=1,\ldots,S$,  built from the trial basis in \eqref{Eq:TimeExp} and \eqref{Eq:SpaceExp}, we obtain the following algebraic system.
\begin{prob}[Algebraic $I_n$-problem]
\label{Prob:AlgSys}
For the vector $\vec X_n$, defined in \eqref{Eq:DefXn} along with \eqref{Eq:SpaceExp2}, of the coefficients of the expansions in \eqref{Eq:SpaceExp}, solve the linear system of equations 
\begin{equation}
\label{Eq:ALS_In}
	\vec T \vec X_n = \vec F_n\,,
\end{equation}
where the matrix $\vec T$ and the right hand side $\vec F_n$ exhibit the  block structure 
\begin{equation}
\label{Eq:DefAab}
\begin{aligned}
\vec T&=\begin{pmatrix}
        \vec K_n^{\tau} \otimes \vec A_{1,h} + \vec M_n^{\tau} \otimes \vec A_{2,h} & - (\vec M_n^{\tau} \otimes \vec H_h)^\top & \vec 0 & (\vec M_n^{\tau} \otimes \vec E_h)^\top\\
        \vec M_n^{\tau} \otimes \vec H_h & \vec K_n^{\tau} \otimes\vec B_h & \vec 0 & \vec 0 \\
        \vec 0 & \vec 0 & \vec K_n^{\tau} \otimes \vec C_{1,h} + \vec M_n^\tau \otimes \vec C_{2,h} & \vec M_n^{\tau} \otimes \vec J_h^\top \\
        \vec M_n^{\tau} \otimes \vec E_h & \vec 0 & -(\vec M_n^{\tau} \otimes \vec J_h) & \vec M_n^{\tau} \otimes \vec D_h
    \end{pmatrix}, \\
    \vec F_n&=
    \begin{pmatrix}
        \vec F_n^{\tau,h} + \vec L_n^{\tau} \otimes (\vec A_{1,h} \vec V_{n-1,k}) \\
        \vec L_n^{\tau} \otimes (\vec B_h \vec \Sigma_{n-1,k})\\
        \vec G_n^{\tau,h} + \vec L_n^\tau \otimes (\vec C_h \vec P_{n-1,k}) \\
        \vec 0
    \end{pmatrix}.
\end{aligned}
\end{equation}
\end{prob}
For our choice of the discontinuous finite elements, the explicit representation of the submatrices in \eqref{Eq:DefAab} is given by 
\begin{equation*}
\begin{aligned}
    &(\vec K_n^\tau)_{i,j} := \langle \partial_t\theta_i(t), \theta_j(t)\rangle_\nu + \theta_i^+(t_n)\theta_j^+(t_n), \quad
    &&(\vec M_n^\tau)_{i,j} := \langle \theta_i(t), \theta_j(t)\rangle, \\
    &(\vec A_{1,h})_{p,q} := \langle \rho \vec \phi_q(\vec x), \vec \phi_p(\vec x) \rangle, \quad
    &&(\vec A_{2,h})_{p,q} := \langle \alpha^2 \vec K \vec \phi_q(\vec x), \vec\phi_p(\vec x) \rangle + \frac{\gamma}{h}\langle \vec \phi_q(\vec x), \vec \phi_p(\vec x) \rangle_{\Gamma_v^D}, \\
    &(\vec B_h)_{o,w} := \langle \vec S \vec \chi_w(\vec x), \vec \chi_o(\vec x) \rangle, \quad && (\vec C_{1,h})_{r,s}:= \langle c_0 \psi_s, \psi_r\rangle, \\ 
   &(\vec C_{2,h})_{r,s}:=\frac{\gamma}{h}\langle \psi_s(\vec x), \psi_r(\vec x) \rangle_{\Gamma_p^D}, \quad
    &&(\vec D_h)_{p,q} := \langle \vec K^{-1}\vec \phi_q(\vec x), \vec \phi_p(\vec x)\rangle, \\
    &(\vec E_h)_{p,q} := -\langle \alpha \vec K^{-1} \vec \phi_q,\vec \phi_p\rangle, \\
    &(\vec H_h)_{p,w} := \langle \Dv_h \vec \chi_w, \vec \phi_p \rangle + \sum_{e\in\mathcal{E}_h^i}\langle \lsem \vec \chi_w \rsem \cdot \vec n_e,\ldblbrace\vec \phi_p \rdblbrace \rangle &&+ \sum_{e\in\Gamma_h^D}\langle \vec \chi_w \cdot \vec n_e, \vec \phi_p \rangle - \sum_{e\in\Gamma_h^N}\langle \vec \chi_w \cdot \vec n_e, \vec \phi_p \rangle, \\
    &(\vec J_h)_{r,q}:=\langle \dv_h \vec \phi_q, \psi_r \rangle + \sum_{e\in\mathcal{E}_h^i}\langle \lsem \vec \phi_q \rsem \cdot \vec n_e,\ldblbrace\vec \psi_r \rdblbrace \rangle &&+ \sum_{e\in\Gamma_h^D}\langle \phi_q \cdot \vec n_e, \vec \psi_r \rangle - \sum_{e\in\Gamma_h^N}\langle \phi_q \cdot \vec n_e, \vec \psi_r \rangle\,. 
\end{aligned}
\end{equation*}
The subvectors in \eqref{Eq:DefAab} are defined by
\begin{align*}
    &(\vec L_n^\tau)_i := \theta_i(t_{n-1}), \\
    &(\vec F_n^{\tau,h})_{i\cdot dR + p} := \langle \rho \vec f(\vec x, t), \theta_i(t)\vec \phi_p(\vec x)\rangle + \sum_{e\in\Gamma_v^D}\frac{\gamma}{h}\langle\vec v_D, \vec \phi_p\rangle -\sum_{e\in\Gamma_v^N}\langle \vec t_{\vec \sigma}, \vec \phi_p\rangle, \\
    &(\vec G_n^{\tau,h})_{i\cdot R + r} := \langle c_0 g(\vec x,t), \theta_i(t)\psi_r(\vec x)\rangle+ \sum_{e\in\Gamma_v^D}\frac{\gamma}{h}\langle p_D, \psi_r\rangle +\sum_{e\in\Gamma_v^N}\langle \vec t_{\vec \sigma}, \vec \phi_r\rangle\,. 
\end{align*}
Here, the indices satisfy that $i,j\in\{0,1,\ldots,n-1\}$, $r,s\in\{1, 2, \ldots, R\}$, $p,q\in\{1, 2, \ldots, d\cdot R\}$ and $o,w\in\{1, 2, \ldots, \frac{1}{2}(d^2+d)\cdot R\}$.

\subsection{Geometric multigrid preconditioner}
\begin{figure}[t]
\centering
    \centering
    \begin{tikzpicture}[
    anchor=north west,
    thick,
    x=1.5cm,
    y=1.5cm,
    font=\scriptsize
]
   \draw[blue,-latex] (.75,.25) --
   node[text=blue,right,anchor=west,pos=0.4]{\:Prolongate
     $c_1=\mathcal{P}(\mathbf{d}_0)$} ++(1,1);%
   \draw[red,latex-] (.75,.25) --
   node[text=red,left,anchor=east,pos=.3]{Restrict
     $\mathbf{r}_{0}=\mathcal{R}(\mathbf{r}_1)\:$}++(-1,1);%
   \draw[blue, shift={(2,2)},latex-] (.75,.25) -- ++(-1,-1);%
   \draw[red, shift={(-2,2)},-latex] (.75,.25) -- ++(1,-1);%
   \draw[blue, shift={(3,3)},latex-] (.75,.25)
   --node[text=blue,right,anchor=west,pos=0.6]{\:Prolongate
     $c_L=\mathcal{P}(\mathbf{d}_{L-1})$} ++(-1,-1);%
   \draw[red, shift={(-3,3)},-latex] (.75,.25) --
   node[text=red,left,anchor=east,pos=.7]{Restrict
     $\mathbf{r}_{L-1}=\mathcal{R}(\mathbf{r}_L)\:$} ++(1,-1);%
   \draw (0,0) -- (1,0) -- ++(.5,.5) -- ++(-1,0) -- (0,0);%
   \def\points{(-1,1), (1,1)}; %
   \foreach \p in \points {%
     \draw[shift={\p}] (0,0) -- (1,0) -- ++(.5,.5) -- ++(-1,0) -- (0,0); %
     \draw[shift={\p}] (0.5, 0) -- ++ (.5,.5); %
     \draw[shift={\p}] (0.25,.25) -- ++ (1,0); %
   }%
   \def\points{(2,2), (-2,2)}%
   \foreach \p in \points {%
     \draw[shift={\p}] (0,0) -- (1,0) -- ++(.5,.5) -- ++(-1,0) -- (0,0);%
     \foreach \i in {0.25, 0.5, 0.75}{%
       \draw[shift={\p}] (\i, 0) -- ++ (.5,.5);%
     }%
     \foreach \i in {0.125, 0.25, 0.375}{%
       \draw[shift={\p}] (\i,\i) -- ++ (1,0);%
     }%
   }%
   \def\points{(3,3), (-3,3)}%
   \foreach \p in \points {%
     \draw[shift={\p}] (0,0) -- (1,0) -- ++(.5,.5) -- ++(-1,0) -- (0,0);%
     \foreach \i in {0.125, 0.25, 0.375, 0.5, 0.625, 0.75, 0.875}{%
       \draw[shift={\p}] (\i, 0) -- ++ (.5,.5);%
     }%
     \foreach \i in {0.0625, 0.125, 0.1875, 0.25, 0.3125, 0.375, 0.4375}{%
       \draw[shift={\p}] (\i,\i) -- ++ (1,0);%
     }%
   }%
   \node[align=left,anchor=south] at (-2.5,3.5) {Smooth
$\mathbf{d}_{L}=\operatorname{S}(\mathbf{A}_{L},\,\mathbf{b}_{L},\mathbf{d}_{L})$\\
     Residual 
$\mathbf{r}_{L}=\mathbf{b}_{L}-\mathbf{A}_{L}\mathbf{d}_{L}$ };
   \node[align=left,anchor=south] at (4.6,3.5) {Correct $d_L=d_L+c_L$\\
     Smooth 
$\mathbf{d}_{L}=\operatorname{S}(\mathbf{A}_{L},\,\mathbf{r}_{L},\mathbf{d}_{L})$ };
   \begin{scope}
     \tikzstyle{every node}=[fill=white,opacity=.8,text opacity=1,inner
     sep=0.4pt]%
     \node at (-3.,2.25) {Smooth
$\mathbf{d}_{L-1}=\operatorname{S}(\mathbf{A}_{L-1},\,\mathbf{r}_{L-1},\mathbf{d}_{L-1})$};
     \node at (1.25,2.25) {Smooth
       $\mathbf{d}_{L-1}
       =\operatorname{S}(\mathbf{A}_{L-1},\,\mathbf{r}_{L-1},\mathbf{d}_{L-1})$};
   \end{scope}
\node[anchor=north] at
   (.5,0) {Direct solve $\mathbf{d_0}= \mathbf{A}_0^{-1}\mathbf{r}_{0}$};
\end{tikzpicture}
\caption{Multigrid V-Cycle used for each preconditioning step in the GMRES-solver.}
\label{fig:vcycle}
\end{figure}
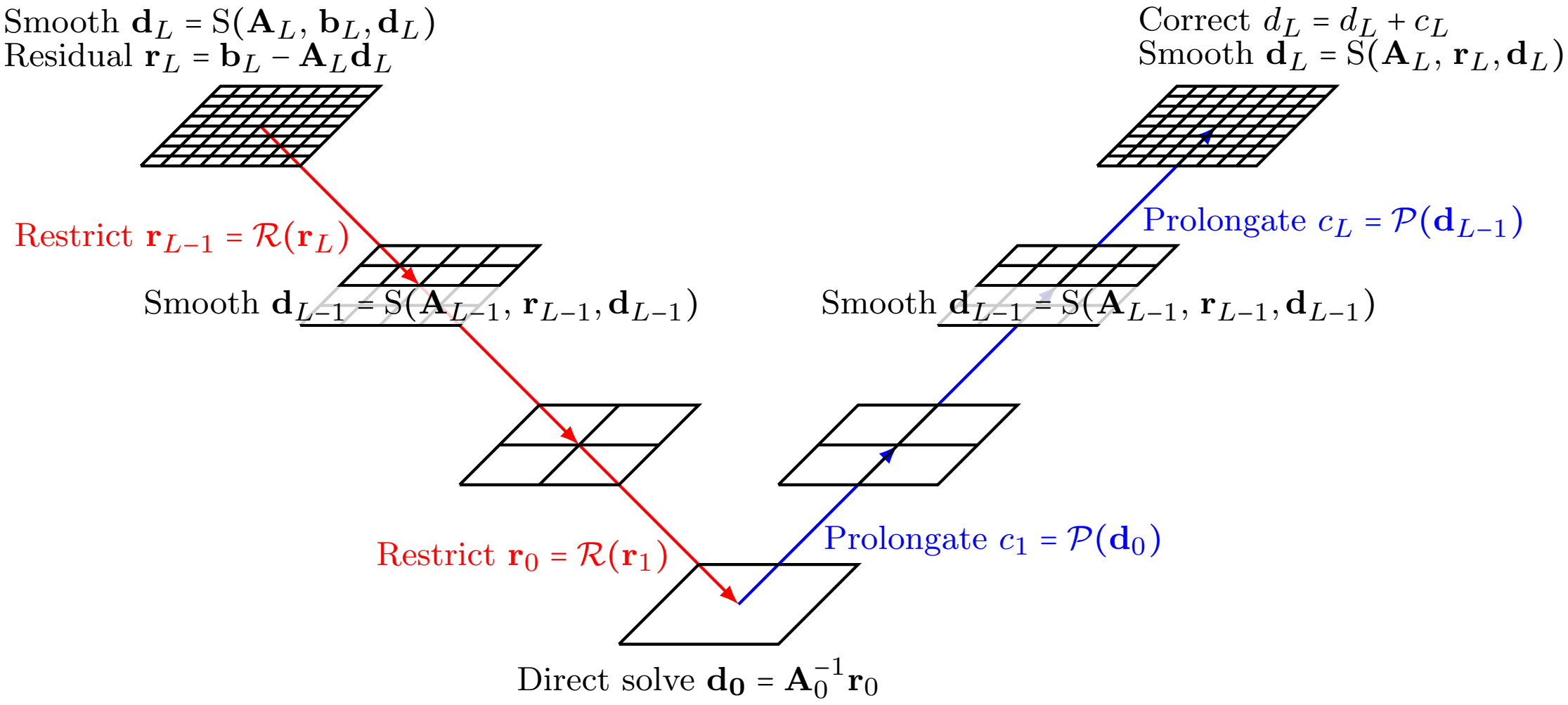

Increasing the piecewise polynomial degree in time $k$ enhances the complexity of the block structure of the system matrix $\vec T$ in \eqref{Eq:DefAab} through the tensor product with the time discretization matrix in \eqref{Eq:DefAab}. This imposes an additional facet of challenge on the construction of efficient preconditioners for \eqref{Eq:ALS_In}. We solve the linear system \eqref{Eq:ALS_In} for the unknown $\vec X_n$ on the subinterval $I_n$ by flexible GMRES iterations \cite{S03} that are preconditioned by a single multigrid $V$-cycle step of a geometric multigrid (GMG) algorithm \cite{TOS01}, pictured in Figure \ref{fig:vcycle}.

The multigrid cycle uses canonical restriction and prolongation operators. On each grid level $\mathcal T_l$ for $l=1,\ldots,L$, the residual is smoothed by a local Vanka-Patch operator \cite{AB23}, which showed robust and effective smoothing properties in previous research applied to the hyperbolic-parabolic poroelasticity equation \cite{AB23} and the elastic wave equation \cite{PB25}. The Vanka smoother is applied on patches of elements, which construction is visualized in Fig. \ref{fig:patch}. For our computations we mainly choose $J_{\max}=4$ smoothing steps, as for most cases it offers the best balance between effective and fast smoothing as showcased later on in Section \ref{Sec:NumExp}. Lastly the parallel direct solver is applied to the problem on the coarsest grid $\mathcal T_0$. The implementation is done in an inhouse code based on the \texttt{deal.II} finite element library \cite{AetAl24}. Precisely, for prolongation and restriction the deal.II routines \texttt{MultiGrid} and \texttt{MGTransferPrebuilt} are used. 

Our smoother is a collective Vanka-type method tailored to the first-order Biot system. This adaptation is explained in detail now. Let the linear system on multigrid level $l$ be given by 
\[
  \vec T_l \vec d_l = \vec b_l \,.
\]
For each grid node $\xi_l^m$ with $m=1,\ldots,M_l$, we construct a patch
\[
  T_l^m := \bigcup \{ K \in \mathcal T_l \mid \xi_l^m \in \overline K \},
\]
consisting of cells that include this grid node and denote by $Z_l(P_l^m)$ the set of global degrees of freedom associated with $P_l^m$ and by
$C_l^m = \operatorname{card}(Z_l(P_l^m))$ its cardinality.  
The local restriction operator
\begin{equation}
  (\vec R_{P_l^m}\vec d)[\hat\mu]
  = \vec d[\operatorname{dof}(P_l^m,\hat\mu)]
\end{equation}
extracts patch-local vectors, and the corresponding local matrix is formed as
\begin{equation}
  \vec T_{P_l^m}[\hat\nu,\hat\mu]
  = \vec T_l[\operatorname{dof}(P_l^m,\hat\nu),\operatorname{dof}(P_l^m,\hat\mu)] .
\end{equation}

The patchwise Vanka update for the smoothing step is then defined by
\begin{equation}
\label{Eq:loc}
  \vec S_{P_l^m}(\vec d)
  = \vec R_{P_l^m}\vec d
  + \omega\, \vec T_{P_l^m}^{-1}\vec R_{P_l^m}(\vec b_l - \vec T_l \vec d) ,
\end{equation}
with underrelaxation parameter $\omega=0.7$.  
The patch updates are finally scattered back to the global vector.  
After applying all patch updates, their contributions are averaged before updating $\vec d$.  
This averaging step is crucial for robustness and convergence of the GMRES--GMG method.
\hfill
\begin{figure*}[t!]
    \centering
    \begin{subfigure}[t]{0.43\textwidth}
        \centering
        \begin{tikzpicture}[
    line join=round,
    line cap=round,
    vertex/.style={circle,fill=black,inner sep=1.5pt}
    ]
    \draw[gray!60] (0,0) grid (3,3);
    \draw[gray!70, very thick] (0,0) rectangle (3,3);
    \draw[very thick] (1,1) rectangle (2,2);
    \draw[blue,dashed,very thick] (0,0) rectangle (2,2);
    \draw[red,dashed,very thick] (1,1) rectangle (3,3);

    \foreach \x/\y in {1/1,2/1,1/2,2/2}
        \node[vertex] at (\x,\y) {};

    \node at (.4,.4) {\textcolor{blue}{$P_l^0$}};
    \node at (2.6,2.6) {\textcolor{red}{$P_l^2$}};
    \foreach \x/\y/\n in {
        1.2/1.2/0, 1.8/1.2/1,
        1.8/1.8/2, 1.2/1.8/3}
        \node at (\x,\y) {\tiny $\n$};
    \end{tikzpicture}
    \caption{Two out of four patches used for the smoothing on the central element in 2D.}
    \end{subfigure}%
    \begin{subfigure}[t]{0.5\textwidth}
        \centering
        \begin{tikzpicture}[
    x={(1cm,0cm)},
    y={(0cm,1cm)},
    z={(0.7cm,0.45cm)},
    line join=round,
    line cap=round,
    vertex/.style={circle,fill=black,inner sep=1.5pt}
]
\foreach \z in {0,3}
    \draw[gray!100,very thick]
        (0,0,\z)--(3,0,\z)--(3,3,\z)--(0,3,\z)--cycle;
\foreach \x/\y in {0/0,3/0,3/3,0/3}
    \draw[gray!100,very thick] (\x,\y,0)--(\x,\y,3);

\foreach \z in {0,2}
    \draw[blue,dashed,very thick]
        (0,0,\z)--(2,0,\z)--(2,2,\z)--(0,2,\z)--cycle;
\foreach \x/\y in {0/0,2/0,2/2,0/2}
    \draw[blue,dashed,very thick] (\x,\y,0)--(\x,\y,2);

\draw[blue!60]
    (1,0,0)--(1,2,0)--(1,2,2)--(1,0,2)--cycle;
\draw[blue!60]
    (0,1,0)--(2,1,0)--(2,1,2)--(0,1,2)--cycle;
\draw[blue!60]
    (0,0,1)--(2,0,1)--(2,2,1)--(0,2,1)--cycle;
\draw[blue!60]
    (0,1,1) -- (2,1,1);   
\draw[blue!60]
    (1,0,1) -- (1,2,1);   
\draw[blue!60]
    (1,1,0) -- (1,1,2);   

\node at (-0.6,0.5,0) {\textcolor{blue}{$P_l^0$}};

\foreach \z in {1,3}
    \draw[red,dashed,very thick]
        (1,1,\z)--(3,1,\z)--(3,3,\z)--(1,3,\z)--cycle;
\foreach \x/\y in {1/1,3/1,3/3,1/3}
    \draw[red,dashed,very thick] (\x,\y,1)--(\x,\y,3);

\draw[red!60]
    (2,1,1)--(2,3,1)--(2,3,3)--(2,1,3)--cycle;
\draw[red!60]
    (1,2,1)--(3,2,1)--(3,2,3)--(1,2,3)--cycle;
\draw[red!60]
    (1,1,2)--(3,1,2)--(3,3,2)--(1,3,2)--cycle;
\draw[red!60]
    (1,2,2) -- (3,2,2);   
\draw[red!60]
    (2,1,2) -- (2,3,2);   
\draw[red!60]
    (2,2,1) -- (2,2,3);   
\node at (3.6,2.5,3) {\textcolor{red}{$P_l^6$}};

\draw[black,very thick]
    (1,1,1)--(2,1,1)--(2,2,1)--(1,2,1)--cycle
    (1,1,2)--(2,1,2)--(2,2,2)--(1,2,2)--cycle;

\foreach \x/\y in {1/1,2/1,2/2,1/2}
    \draw[black,very thick] (\x,\y,1)--(\x,\y,2);

\foreach \x/\y in {1/1,2/1,1/2,2/2}{
        \node[vertex] at (\x,\y,1) {};
        \node[vertex] at (\x,\y,2) {};
    }
    \end{tikzpicture}
    \caption{Two out of eight patches used for the smoothing on the central element in 3D.}
    \end{subfigure}
    \caption{Construction of the patches $P_l^m$ used for the smoothing on the central cell element in a $3\times3$ or $3\times3\times3$ grid. Each node of the cell element serves as the central node of its corresponding patch.}
    \label{fig:patch}
\end{figure*}

The discontinuous pressure approximation of the Biot problem involves face terms that couple pressure degrees of freedom across elements. This degrades the effectiveness of elementwise Vanka smoothing, making patchwise Vanka \cite{MA21} on the overlapping sets $P_l^m$ essential for good convergence properties. However the payoff is the increased size of the local problems on the patches which are solved directly in \eqref{Eq:loc}. These linear systems grow additionally because of the increased number of variables in the first order approximation, making it an effective but also quite expensive smoother. Investigating its efficiency in application to different discretizations and refinements is a key topic in the section \ref{Sec:NumExp}.  

\section{Numerical studies}
\label{Sec:NumExp}
 
In this section we study numerically the proposed space-time finite element and GMRES--GMG solver approach with respect to its computational efficiency. Firstly, we demonstrate the accuracy of solutions in terms of numerical convergence rates. Then, we illustrate the robustness of the GMRES--GMG solver with respect to the resolution in space and time and the polynomial approximation order. This is done for a challenging two-dimensional test problem of practical interest. In particular, we aim to demonstrate the robustness of our first-order approach with respect to layered material and strong heterogeneities with differing material parameters. The numerical convergence of goal quantities of physical interest is investigated in our benchmark setting. 

The implementation of the numerical scheme and the GMRES--GMG solver was done in an in-house high-performance frontend solver for the \texttt{deal.II} library \cite{AetAl24}. For details of the parallel implementation of the geometric multigrid solver we refer to \cite{AB23}. In all numerical experiments, the stopping criterion for the GMRES iterations is an absolute residual smaller than \mbox{1e-8}.
The computations were performed on a Linux cluster with 571 nodes, each of them with 2 CPUs and 36 cores per CPU. The CPUs are \emph{Intel Xeon Platinum 8360Y} with a base frequency of $\SI{2.4}{\giga\hertz}$, a maximum turbo frequency of $\SI{3.5}{\giga\hertz}$ and a level 3 cache of $\SI{54}{\mega\byte}$. Each node has $\SI{252}{\giga\byte}$ of main memory.

\subsection{Accuracy of the discretization: Experimental order of convergence}
\label{Subsec:NumConv}

In \cite{BFA25}, a convergence analysis of the proposed space--time finite element discretization for the first-order evolutionary problem \eqref{Eq:Evol} is developed. In particular, assuming sufficient regularity for the exact solution and choosing polynomial degrees $p$ in space and $k$ in time, the discrete solution $\vec U_{\tau,h}$ satisfies the estimate
\begin{equation}
    \label{eq:error}
    \|\vec U-\vec U_{\tau,h}\|_{\nu}^2 \leq C (1 + T) e^{2\nu T} (\tau^{2(k+1)} + h^{2 r})\,,
\end{equation}
where $\|\cdot\|_{\nu}$ denotes the natural, exponentially weighted in time $L^2$-norm on the space-time domain $\Omega\times (0,T)$.
In \cite{BFA25}, the introduction of a weight $\nu>0$ was necessary to proof well-posedness on an infinite time time interval. On a finite interval, as it is in our numerical examples, it suffices to use the standard $L^2(0,T;B)$ Banach-space and its induced $L^2$-norm by setting $\nu=0$.

To verify the theoretical error estimates, we consider the Biot system \eqref{Eq:Biot} on the space--time domain $\Omega=(0,1)^2$ and $I=(1,2]$ with the manufactured solution
\begin{equation}
    \label{Eq:givensolution}
    \boldsymbol{u}(\boldsymbol{x},t)
    =
    \phi(\boldsymbol{x},t)\,\boldsymbol{E}_2,
    \qquad
    p(\boldsymbol{x},t)
    =
    \phi(\boldsymbol{x},t),
    \qquad
    \phi(\boldsymbol{x},t)
    =
    \sin(\omega_1 t^2)
    \sin(\omega_2 x_1)
    \sin(\omega_2 x_2),
\end{equation}
where $\omega_1=\omega_2=\pi$ and $\boldsymbol{E}_2 \in \mathbb{R}^{2 \times 2}$ denotes the identity matrix. The corresponding rught-hand side functions are computed from the model equations.  

The model parameters are chosen as $\rho = 1.0$, $\alpha = 0.9$, $c_0 = 0.01$, and $\boldsymbol{K} = \boldsymbol{E}_2$. For the elasticity tensor $\boldsymbol{C}$, we assume isotropic material behavior with Young's modulus $E = 100$ and Poisson ratio $\nu = 0.35$, corresponding to the Lam\'e parameters $\lambda = 86.4$ and $\mu = 37.0$.

In the numerical experiments, the convergence in the norm of  $L^\infty(I;L^2(\Omega))$ is also studied. This norm is approximated by evaluating the discrete solution at the Gauss quadrature points $t_{n,m}$ on each time interval $I_n$, i.e.,
\begin{equation*}
    \|w\|_{L^\infty(I;L^2(\Omega))}
    \approx
    \max \left\{
        \|w_{|I_n}(t_{n,m})\|_{L^2(\Omega)}
        \;\middle|\;
        n=1,\dots,N,\;
        m=1,\dots,M
    \right\},
    \qquad M = 100.
\end{equation*}

To study the space--time convergence behavior of the fully discrete scheme \eqref{Eq:FullDisc}, we employ a sequence of uniformly refined quadrilateral meshes. In each refinement step, both the spatial mesh size $h$ and the temporal step size $\tau$ are reduced by a factor of two. The initial discretization parameters are chosen as $h_0 = 1/(2\sqrt{2})$ and $\tau_0 = 0.1$.

We consider combinations of the polynomial degree in time and space given by $(k,p) = (1,2)$, $(k,p) = (2,2)$ an $(k, p) = (3,2)$. The resulting errors and corresponding experimental orders of convergence for the components of $\vec U$ are summarized in Tables~\ref{Tab:1}--\ref{Tab:3}. For clarity, the convergence of the four variables that are condensed in the vector $\vec U$ are analyzed separately. Thereby, convergence of the solution in the energy norm that is naturally associated with the Biot system is also studied; cf.\ \cite[p.~15]{JR18} and \cite{BKR22}. The numerical results confirm the optimal convergence rates from Eq.~\eqref{eq:error} with respect to the polynomial degrees in both space and time.

\begin{table}[h!t]
	\centering
	\begin{tabular}{l}
  \begin{tabular}{cccccccc}
    \toprule
    {$\tau$} & {$h$} &
    { $\|  \vec v - \vec v_{\tau,h}  \|_{L_2(\vec L_2)} $ } & {EOC} &
    { $\|  p - p_{\tau,h}  \|_{L_2(\vec L_2)} $ } & {EOC} &
    { $\|  \vec q - \vec q_{\tau,h}  \|_{L_2(\vec L_2)} $ } & {EOC}  \\
    \cmidrule(r){1-2}
    \cmidrule(lr){3-4}
    \cmidrule(lr){5-6}
    \cmidrule(lr){7-8}
    $\tau_0/2^0$ & $h_0/2^0$ & 2.195e-02 & {--} & 7.472e-03 & {--} & 1.354e-01 & {--} \\
    $\tau_0/2^1$ & $h_0/2^1$ & 6.047e-03 & 1.86 & 1.387e-03 & 2.43 & 3.943e-02 & 1.78 \\
    $\tau_0/2^2$ & $h_0/2^2$ & 1.576e-03 & 1.94 & 2.875e-04 & 2.27 & 1.079e-02 & 1.87 \\
    $\tau_0/2^3$ & $h_0/2^3$ & 3.967e-04 & 1.99 & 6.801e-05 & 2.08 & 2.792e-03 & 1.95 \\
    $\tau_0/2^4$ & $h_0/2^4$ & 9.919e-05 & 2.00 & 1.700e-05 & 2.00 & 6.979e-04 & 2.00 \\
    \bottomrule
  \end{tabular}\\
  \mbox{}\\
  \begin{tabular}{cccccccc}
    \toprule
    {$\tau$} & {$h$} &
    { $\| \vec v - \vec v_{\tau,h}  \|_{L^\infty(\vec L_2)} $ } & {EOC} &
    { $\| p - p_{\tau,h}  \|_{L^\infty(\vec L_2)} $ } & {EOC} &
    { $\| \vec q - \vec q_{\tau,h}  \|_{L^\infty(\vec L_2)} $ } & {EOC}  \\
    \cmidrule(r){1-2}
    \cmidrule(lr){3-4}
    \cmidrule(lr){5-6}
    \cmidrule(lr){7-8}
    $\tau_0/2^0$ & $h_0/2^0$ & 3.581e-02 & {--} & 5.372e-03 & {--} & 2.310e-01 & {--}\\
    $\tau_0/2^1$ & $h_0/2^1$ & 9.397e-03 & 1.93 & 9.431e-04 & 2.51 & 6.542e-02 & 1.82\\
    $\tau_0/2^2$ & $h_0/2^2$ & 2.382e-03 & 1.99 & 2.010e-04 & 2.23 & 1.741e-02 & 1.91\\
    $\tau_0/2^3$ & $h_0/2^3$ & 5.955e-04 & 2.00 & 4.755e-05 & 2.08 & 4.413e-03 & 1.98\\
    $\tau_0/2^4$ & $h_0/2^4$ & 1.488e-04 & 2.00 & 1.180e-06 & 2.01 & 1.103e-03 & 2.00\\
    \bottomrule
  \end{tabular}
\end{tabular}
	\caption{%
		$L^2(L^2)$ and $L^\infty(L^2)$ errors and experimental orders of convergence (EOC) for \eqref{Eq:givensolution} with temporal polynomial degree $k=1$ and spatial degree $r=2$.
	}
	\label{Tab:1}
\end{table}

\begin{table}[h!t]
	\centering
	\begin{tabular}{l}
  \begin{tabular}{cccccccc}
    \toprule
    {$\tau$} & {$h$} &
    { $\|  \vec v - \vec v_{\tau,h}  \|_{L_2(\vec L_2)} $ } & {EOC} &
    { $\|  p - p_{\tau,h}  \|_{L_2(\vec L_2)} $ } & {EOC} &
    { $\|  \vec q - \vec q_{\tau,h}  \|_{L_2(\vec L_2)} $ } & {EOC}  \\
    \cmidrule(r){1-2}
    \cmidrule(lr){3-4}
    \cmidrule(lr){5-6}
    \cmidrule(lr){7-8}
    $\tau_0/2^0$ & $h_0/2^0$ & 2.1950e-02 & {--} & 7.4720e-03 & {--} & 1.3540e-01 & {--} \\
    $\tau_0/2^1$ & $h_0/2^1$ & 6.5558e-03 & 1.78 & 2.0940e-03 & 1.81 & 4.1762e-02 & 1.76 \\
    $\tau_0/2^2$ & $h_0/2^2$ & 1.7240e-03 & 1.87 & 5.4753e-04 & 1.88 & 1.0922e-02 & 1.86 \\
    $\tau_0/2^3$ & $h_0/2^3$ & 4.3439e-04 & 2.00 & 1.3966e-04 & 1.99 & 2.7652e-03 & 1.99 \\
    $\tau_0/2^4$ & $h_0/2^4$ & 1.0978e-04 & 2.00 & 3.5291e-05 & 1.99 & 7.0219e-04 & 2.00 \\
    \bottomrule
  \end{tabular}\\
  \mbox{}\\
  \begin{tabular}{cccccccc}
    \toprule
    {$\tau$} & {$h$} &
    { $\| \vec v - \vec v_{\tau,h}  \|_{L^\infty(\vec L_2)} $ } & {EOC} &
    { $\| p - p_{\tau,h}  \|_{L^\infty(\vec L_2)} $ } & {EOC} &
    { $\| \vec q - \vec q_{\tau,h}  \|_{L^\infty(\vec L_2)} $ } & {EOC}  \\
    \cmidrule(r){1-2}
    \cmidrule(lr){3-4}
    \cmidrule(lr){5-6}
    \cmidrule(lr){7-8}
    $\tau_0/2^0$ & $h_0/2^0$ & 3.5810e-02 & {--} & 5.3720e-03 & {--} & 2.3100e-01 & {--}\\
    $\tau_0/2^1$ & $h_0/2^1$ & 1.0530e-02 & 1.79 & 1.6810e-03 & 1.74 & 6.4994e-02 & 1.82\\
    $\tau_0/2^2$ & $h_0/2^2$ & 2.8152e-03 & 1.88 & 4.4968e-04 & 1.87 & 1.7443e-02 & 1.86\\
    $\tau_0/2^3$ & $h_0/2^3$ & 7.1542e-04 & 2.00 & 1.1457e-04 & 1.99 & 4.4688e-03 & 1.99\\
    $\tau_0/2^4$ & $h_0/2^4$ & 1.8109e-04 & 2.00 & 2.9876e-05 & 1.99 & 1.1241e-03 & 2.00\\
    \bottomrule
  \end{tabular}
\end{tabular}
	\caption{%
		$L^2(L^2)$ and $L^\infty(L^2)$ errors and experimental orders of convergence (EOC) for \eqref{Eq:givensolution} with temporal polynomial degree $k=2$ and spatial degree $r=2$.
	}
	\label{Tab:2}
\end{table}

\begin{table}[h!t]
\centering
    \begin{tabular}{l}
    \begin{tabular}{cccccccc}
    \toprule
    {$\tau$} & {$h$} &
    { $\|  \vec v - \vec v_{\tau,h}  \|_{L_2(\vec L_2)} $ } & {EOC} &
    { $\|  p - p_{\tau,h}  \|_{L_2(\vec L_2)} $ } & {EOC} &
    { $\|  \vec q - \vec q_{\tau,h}  \|_{L_2(\vec L_2)} $ } & {EOC}  \\
    \cmidrule(r){1-2}
    \cmidrule(lr){3-4}
    \cmidrule(lr){5-6}
    \cmidrule(lr){7-8}
    $\tau_0/2^0$ & $h_0/2^0$ & 3.206e-03 & {--} & 6.942e-04 & {--} & 2.013e-02 & {--} \\
    $\tau_0/2^1$ & $h_0/2^1$ & 4.355e-04 & 2.88 & 6.714e-05 & 3.37 & 2.870e-03 & 2.81 \\
    $\tau_0/2^2$ & $h_0/2^2$ & 5.675e-05 & 2.94 & 7.107e-06 & 3.24 & 3.872e-04 & 2.89 \\
    $\tau_0/2^3$ & $h_0/2^3$ & 7.143e-06 & 2.99 & 8.346e-07 & 3.09 & 4.977e-05 & 2.96 \\
    $\tau_0/2^4$ & $h_0/2^4$ & 8.929e-07 & 3.00 & 1.036e-07 & 3.01 & 6.221e-06 & 3.00 \\
    \bottomrule
  \end{tabular}\\
  \mbox{}\\
  \begin{tabular}{cccccccc}
    \toprule
    {$\tau$} & {$h$} &
    { $\| \vec v - \vec v_{\tau,h}  \|_{L^\infty(\vec L_2)} $ } & {EOC} &
    { $\| p - p_{\tau,h}  \|_{L^\infty(\vec L_2)} $ } & {EOC} &
    { $\| \vec q - \vec q_{\tau,h}  \|_{L^\infty(\vec L_2)} $ } & {EOC}  \\
    \cmidrule(r){1-2}
    \cmidrule(lr){3-4}
    \cmidrule(lr){5-6}
    \cmidrule(lr){7-8}
    $\tau_0/2^0$ & $h_0/2^0$ & 9.471e-03 & {--} & 4.644e-03 & {--} & 7.294e-02 & {--}\\
    $\tau_0/2^1$ & $h_0/2^1$ & 1.251e-03 & 2.92 & 4.369e-04 & 3.41 & 1.092e-02 & 2.74\\
    $\tau_0/2^2$ & $h_0/2^2$ & 1.586e-04 & 2.98 & 4.592e-05 & 3.25 & 1.504e-03 & 2.86\\
    $\tau_0/2^3$ & $h_0/2^3$ & 1.983e-05 & 3.00 & 5.393e-06 & 3.09 & 1.987e-04 & 2.92\\
    $\tau_0/2^4$ & $h_0/2^4$ & 2.478e-06 & 3.00 & 6.649e-07 & 3.02 & 2.501e-05 & 2.99\\
    \bottomrule
  \end{tabular}
\end{tabular}	
	\caption{%
		$L^2(L^2)$ and $L^\infty(L^2)$  errors and experimental orders of convergence (EOC) with temporal polynomial degree $k=2$ and spatial degree $r=3$.
	}
	\label{Tab:3}
\end{table}

\subsection{Computational efficiency: Accuracy of goal quantities and statistics of the GMRES--GMG solver in a 2d benchmark}
\label{Subsec:CompEff}

\begin{minipage}{0.35\textwidth}
\centering
\vbox to 6cm{%
    \vfill
    \begin{tikzpicture}[scale=5]
        \draw[thick] (0,0) rectangle (1,1);

        \draw[->, thick] (0,1) -- (0,1.1) node[left] {$y$};
        \draw[->, thick] (1,0) -- (1.1,0) node[right] {$x$};

        \fill[gray!40] (0.25,0.25) rectangle (0.75,0.75);

        \node at (0.5,0.5) {$\Omega_s$};
        \node at (0.125,0.85) {$\Omega$};

        \draw[thick,domain=0:1,samples=50,smooth,variable=\x]
            plot (\x,1.2);

        \foreach \xx in {0,0.125,0.25,0.375,0.5,0.625,0.75,0.875,1}
            \draw[-{Latex[length=3pt,width=4pt]},very thick] (\xx,1.2) -- (\xx,1);

        \draw[dashed] (0,0.2) -- (1,0.2);
        \node at (0.1, 0.15) {$\Gamma_m$};
    \end{tikzpicture}
}

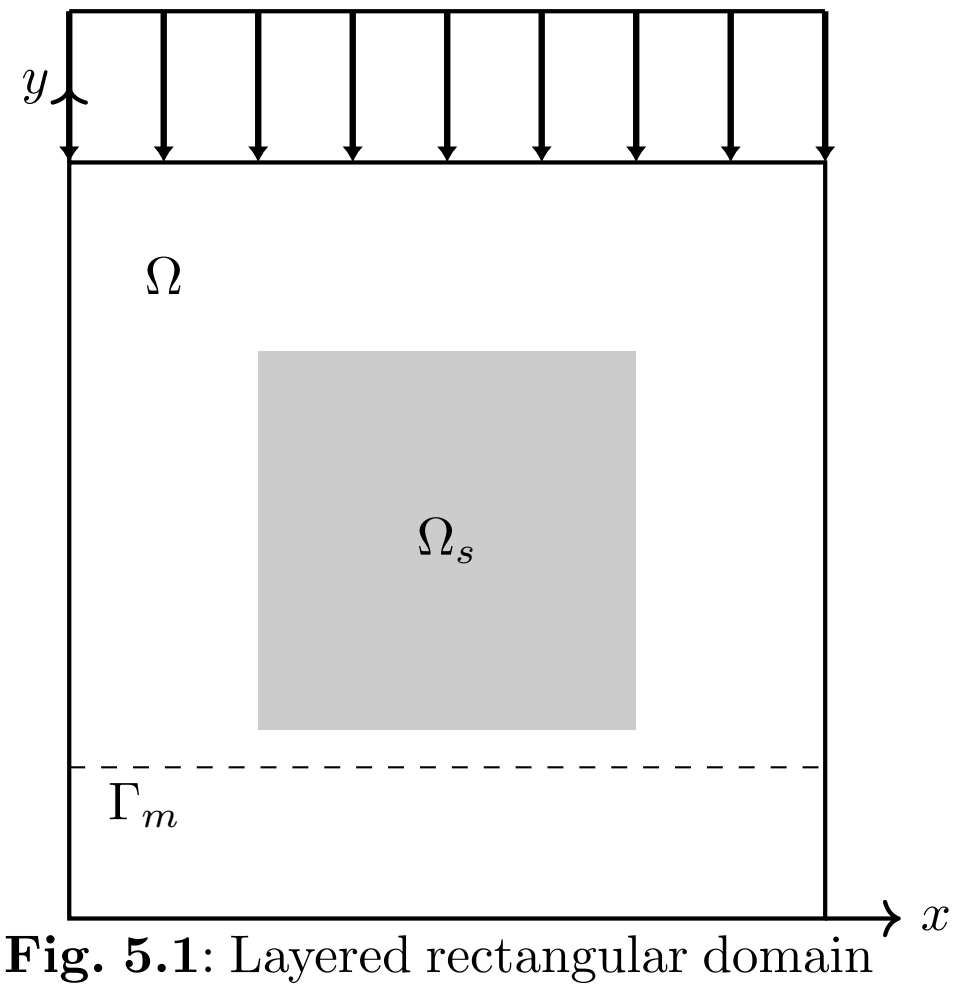
\captionof{figure}{Layered rectangular domain and imposed force on top boundary.}
\label{fig:domain}
\end{minipage}
\hfill
\begin{minipage}{0.55\textwidth}
\centering
\vbox to 6cm{%
    \vfill
    \includegraphics[height=6cm]{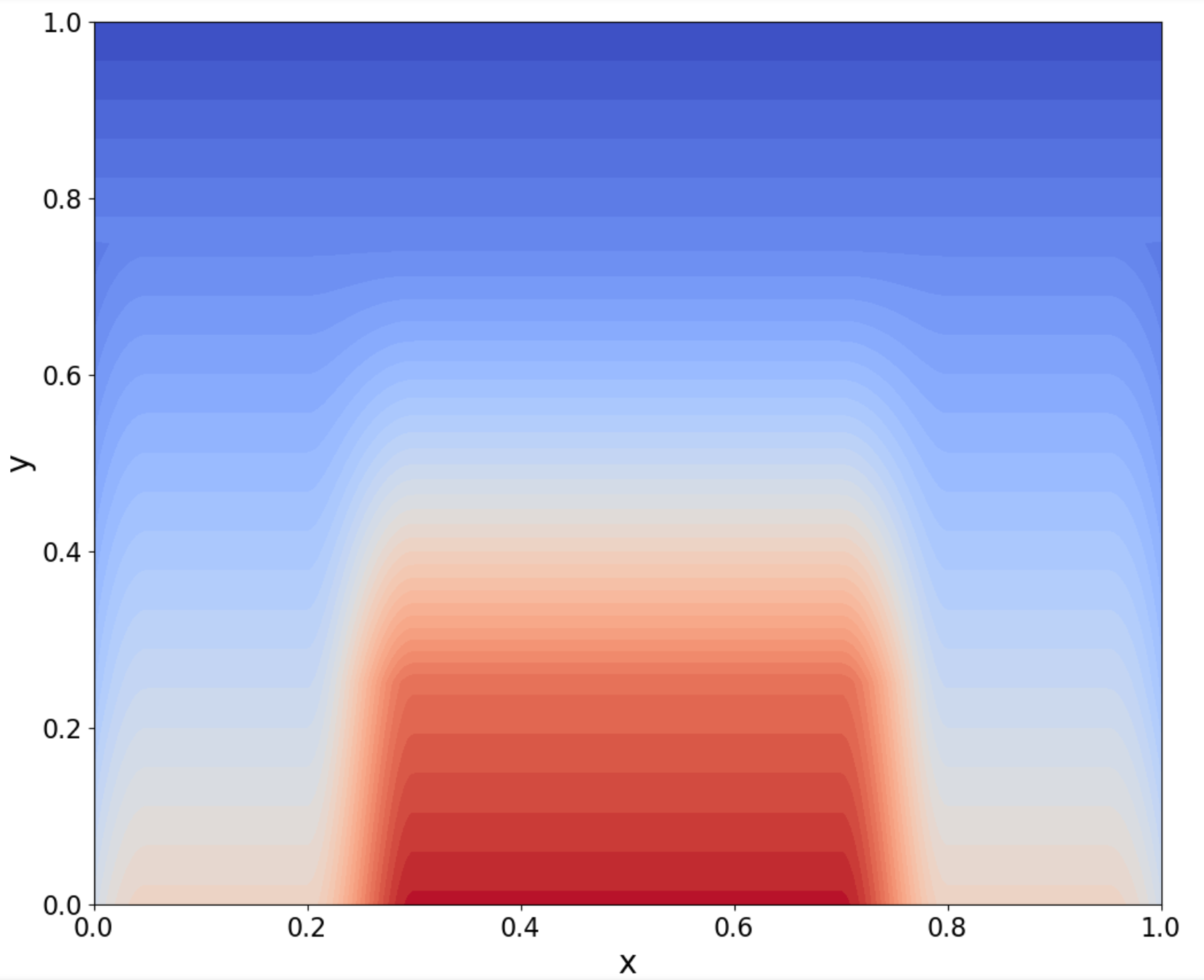}
}
\captionof{figure}{Distribution of the normal stress $\sigma_{yy}$ inside the domain $\Omega$.}
\label{fig:colorplot}
\end{minipage}

For a two-dimensional problem configuration of practical interest (cf.~\cite[Sec.~5.1]{BRK17}), we study the potential of the proposed approach to compute reliably and efficiently goal quantities of physical interest that are defined in \eqref{Eq:DefGQ2d}. Concurrently, we analyze the convergence and performance properties of the GMRES-GMG solver of Sec.~\ref{Sec:AlgSol} for our families of space-time finite element methods. More precisely, we consider the quadratic domain $\Omega=[0,1]\times[0,1]\subset \R^2$ along with the boundaries for $\Gamma_{\vec v}^d=\Gamma_p^N=\{0\}\times[0,1]\;\bigcup\;\{1\}\times[0,1]\bigcup\;[0,1]\times\{0\}$ and $\Gamma_{\vec v}^N=\Gamma_p^d=[0,1]\times\{1\}$ that prescribe normal Dirichlet and Neumann boundary conditions for $\vec v$ and $p$ on the different parts of $\partial \Omega$. By normal Dirichlet boundary conditions we refer to directional homogeneous boundary conditions on the boundary, which read as 
\begin{equation}
	\label{Eq:BCd2d}
	\vec v \cdot \vec n = 0 \qquad \quad \text{on}\;\; \Gamma^d_{\vec u} \times (0,T]\,.
\end{equation}
In the definition of $A_\gamma$ in \eqref{Eq:Def} the condition \eqref{Eq:BCd2d} still needs to be implemented properly. For instance, for the left boundary of the rectangular domain $\Omega$ the first boundary equation in \eqref{Eq:biot1} implies that
\begin{equation*}
	\vec v_{\tau,h}\cdot \vec n = v_{\tau,h,1} = 0\,, \quad \text{for}\;\; \vec v_{\tau,h}=(v_{\tau,h,1},v_{\tau,h,2})^\top\,.
\end{equation*}
By the second of the conditions in \eqref{Eq:BCd2d} we get for the second of the terms on the right-hand of \eqref{Eq:Def} that 
\begin{equation}
	\langle \vec v_{\tau,h}, \vec \phi_{\tau,h} \rangle_{\Gamma_{\vec u}^l}  = \langle \vec v\cdot \vec n, \vec \phi_{\tau,h} \cdot \vec n \rangle_{\Gamma_{\vec u}^d} \,. 
\end{equation}
Coercivity of the resulting form $A_\gamma$ is still ensured.
On the upper part of the boundary for $\Gamma^N_{\vec v}=(0,1) \times \{1\}$ we impose the traction force (cf.\ \eqref{Eq:HPS_5})
\begin{equation}
\label{Def:eta}
    \vec \eta_\sigma:=
    \begin{pmatrix}
        0 \\
        -s(t)\sin(2\pi t)
    \end{pmatrix}, \quad s(t):=\begin{cases} 1, & t<2.5, \\ 0, & t\geq2.5. \end{cases}
\end{equation}
Inside the computational domain $\Omega$, we define a squared subdomain 
\begin{equation}
  \Omega_s = (0.25, 0.75) \times (0.25, 0.75)
\end{equation}
of different material properties, representing an enclosed layer. Thus a material with heterogeneous material properties is consideresd. The outer region $\Omega \setminus \Omega_s$ corresponds to \emph{sand}, whereas the inner subdomain $\Omega_s$ represents clay.
For the sand region, we put $\rho_{\text{sand}} = 1.0$, $\alpha_{\text{sand}} = 0.9$, $c_{0,\text{sand}} = 0.01$, $\boldsymbol{K}_{\text{sand}} = \boldsymbol{E}_2$ with $\boldsymbol{E}_2 \in \mathbb{R}^{2\times 2}$ denoting the identity matrix. 
The elasticity tensor $\boldsymbol{C}_{\text{sand}}$ is defined for isotropic material properties with Lamé parameters $\lambda_{\text{sand}} = 10^4$ KPa and $\mu_{\text{sand}} = 10^4$ KPa.
For the clay subdomain, we assume more compressible and less permeable material properties with $\rho_{\text{clay}} = 1.2$, $\alpha_{\text{clay}} = 0.95$, $c_{0,\text{clay}} = 0.02$, $\boldsymbol{K}_{\text{clay}} = 0.1\,\boldsymbol{E}_2$. For the elasticity tensor $\boldsymbol{C}_{\text{clay}}$ we have that $\lambda_{\text{clay}} = 5.0 \times 10^4$ KPa and $\nu_{\text{clay}} = 10^4$ KPa. To include the self-weight of the material, we put $\vec f=(0, -9.81)^\top$ representing the gravitational acceleration and $g=0$, modelling the absence of fluid leakage. The final time is set to  $T = 4$.
Figures \ref{fig:domain} and \ref{fig:colorplot} visualize the physics of the underlying problem setting.

\begin{figure}[H]
	\centering
	\subcaptionbox{Benchmark quantity $G_{\vec{v}}$ for refinement levels  ref$_2$ to ref$_5$ and $t\in [0, T]$. \label{fig:G_v_full}}
	[0.7\columnwidth]
	{\includegraphics[width=0.7\textwidth,keepaspectratio]{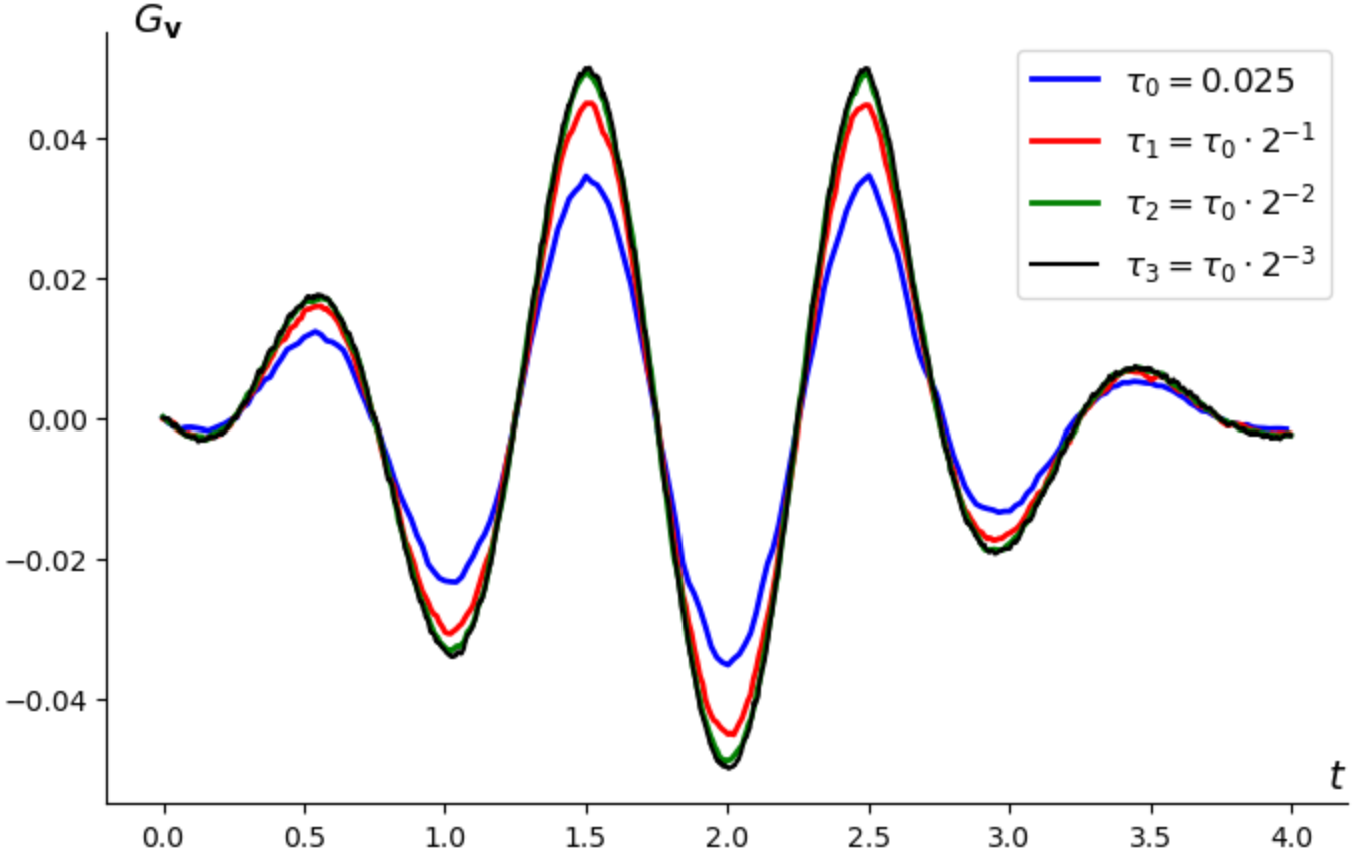}
	}\\

    \subcaptionbox{Benchmark quantity $G_{p}$ for refinement levels  ref$_2$ to ref$_5$ and $t\in [0, T]$. \label{fig:G_p_full}}
	[0.7\columnwidth]
	{\includegraphics[width=0.7\textwidth,keepaspectratio]{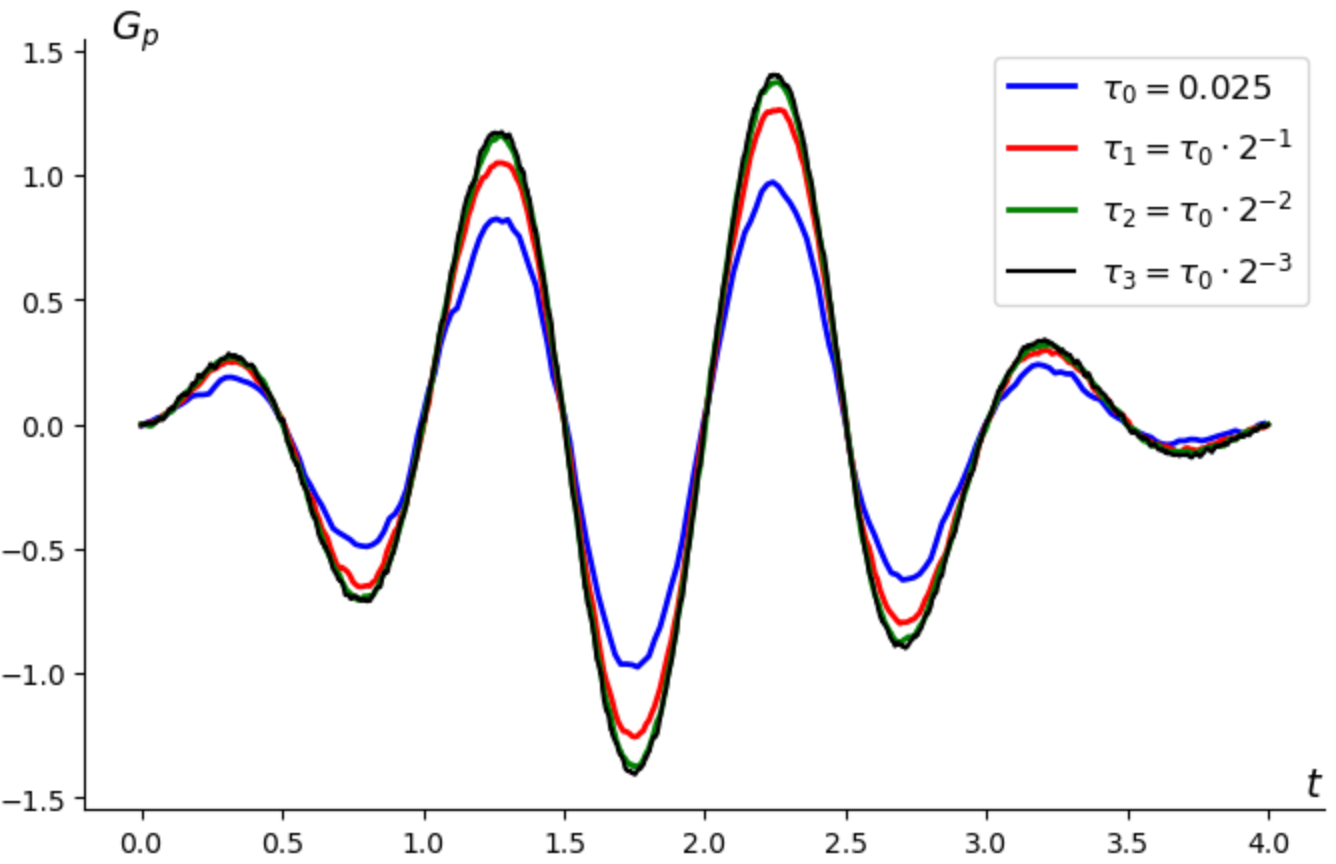}
	}
    \caption{Goal quantities describing the behaviour of the displacement and pressure over time on $\Gamma_m$.}
    \label{Fig:GvGp}
\end{figure}

Our goal quantities of physical interest are defined by the displacement-velocity in the $y$-direction as well as the pressure on a horizontal interface $\Gamma_m$ between the lower boundary of $\Omega_s$ and $\Omega$ as pictured in \ref{fig:domain}. Precisely, we study 
\begin{equation}
	\label{Eq:DefGQ2d}
	G_{\vec{v}} = \int_{\Gamma_m} \vec{v_y} \, \ud o \qquad \text{and} \qquad 
	G_{p} = \int_{\Gamma_m} p \, \ud o \qquad \text{for}\;\; \Gamma_m:= (0,1)\times\{0.25\}.
\end{equation}
For the numerical computations we set the step size of the coarsest space-time mesh to $h_0=0.125$ and $\tau=0.05$. Further spatial refinements lead to $h_r=h_0\cdot2^{-r}$ and $\tau_i=\tau_0\cdot2^{-i}$. Figures \ref{fig:G_v_full} and \ref{fig:G_p_full} represent the Goal quantities throughout the time domain with different spatial refinements for the spatial discretization order of $p=2$ and time discretization order $k=1$. The computed goal quantities are illustrated in Figure \ref{Fig:GvGp}. Their numerical convergence in time is nicely demonstrated. We observe an increasing amplitude in their oscillating profiles until $t=2.5$ is reached and the driving force \eqref{Def:eta} is cut off. 

\begin{figure}[H]
\centering
     \subcaptionbox{Normal stress $\sigma_{yy}$ for refinement levels $r=2$ to $r=5$ at the time $t=2.25$. 
     \label{fig:sigma_yy_full}}
	[0.7\columnwidth]
	{\includegraphics[width=0.7\textwidth,keepaspectratio]{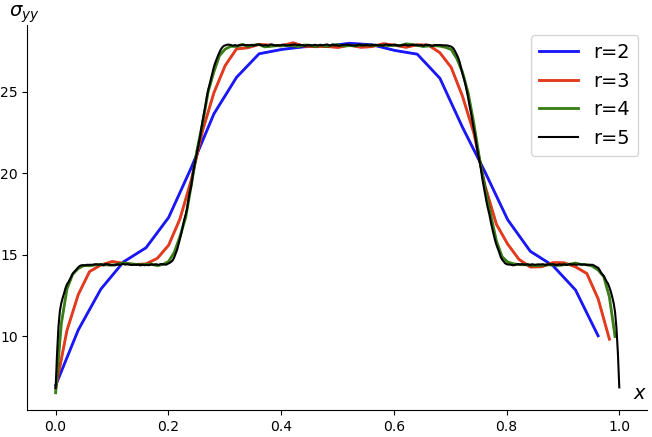}
	}

    \subcaptionbox{Shear stress $\sigma_{xy}$ for refinement levels $r=2$ to $r=5$ at the time $t=2.25$. 
     \label{fig:sigma_xy_full}}
	[0.7\columnwidth]
	{\includegraphics[width=0.7\textwidth,keepaspectratio]{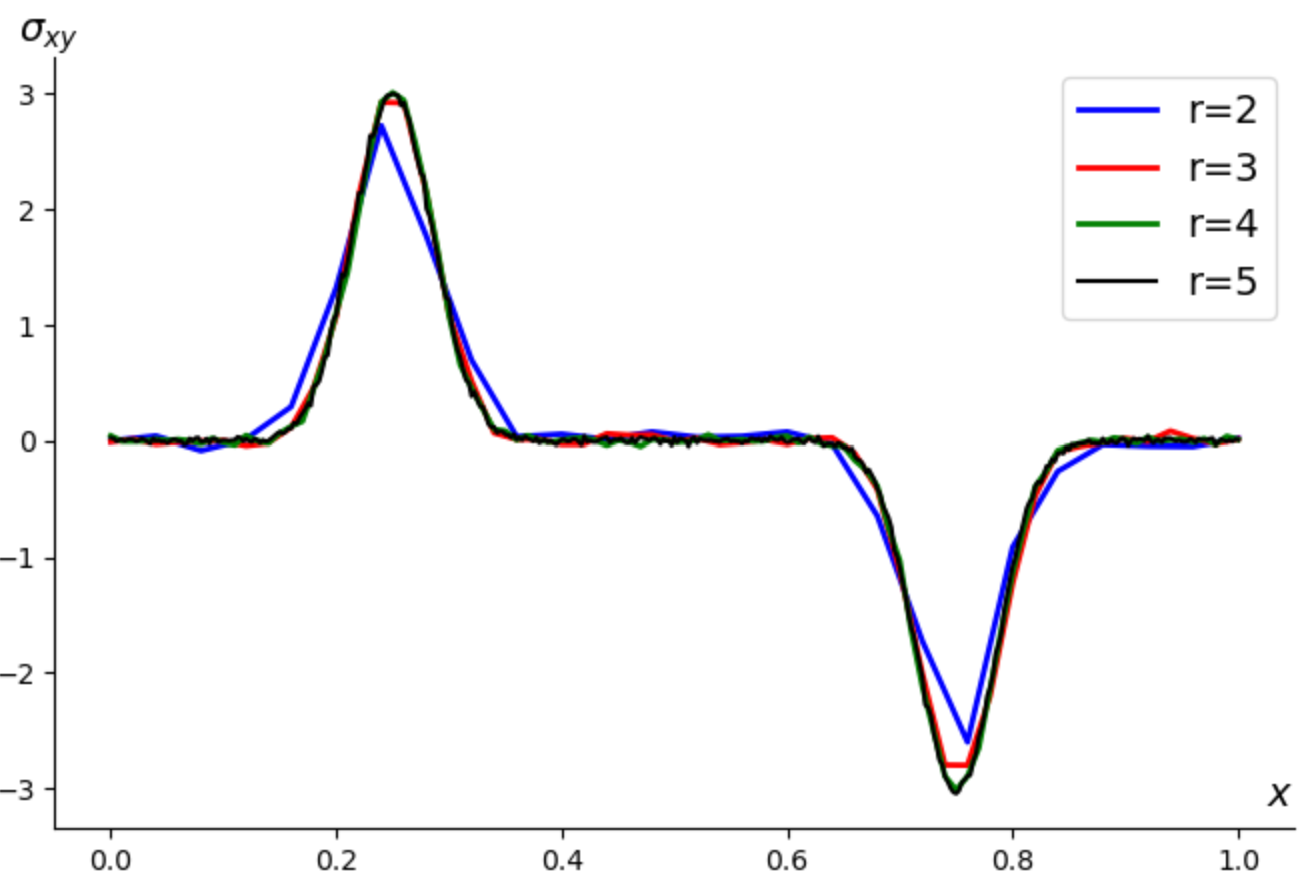}
	}
    \caption{Normal and sheer stress on the boundary $\Gamma_m$ to the time $t=2.25$.}
    \label{Fig:Gsigma}
\end{figure}

In Figures \ref{fig:sigma_yy_full} and \ref{fig:sigma_xy_full} we further illustrate the stress tensor components $\sigma_{yy}$ and $\sigma_{xy}$ at the time point $t=2.25$. The convergence in space can be observed as sharp curves are approximated more precisely for more refined grids. 


In Table \ref{Tab:GMRES} we summarize convergence statics of our GMG-preconditioned GMRES algebnraic solver. We present the average number of required iterations, measured over all time steps, of the GMG-GMRES algorithm to solve the algebraic system, up to a relative tolerance of $\tau_{\text{tol}}=10^{-8}$. We compare the iterations counts for different levels of refinement, discretization orders and jumps in the Lamé parameter $\chi:=\frac{\lambda_{\text{clay}}}{\lambda_{sand}}$. Further a comparison with our approach, presented in \cite{AB23}, that is built on the second-order-in-space Biot model formulation (three-field approach), is done. For the latter we chose a $\mathbb Q_r^2/\mathbb P_{r-1}^{\text{disc}}$ inf-sup stable finite element pairs with polynomial orders adjusted to achieve the same convergence orders as the first-order-in-space approach. We can observe that even for relatively small jumps, the first-order-in-space approach requires slightly less GMRES iterations then its counterpart, even though the local problems solved in \eqref{Eq:loc} are significantly larger due to the usage of discontinuous finite elements and a higher number of variables in the four-field evolutionary model formulation. In particular, the actual gain in computational efficiency occurs in problems with large jumps in material parameters. This underlines that the first-order-in-space discretization allows for a more robust algorithm for larger jumps in material parameters.

Lastly we would like to vary the number of smoothing steps in the GMG preconditioner to investigate how the number of GMRES iterations and the wall-clock time behave, so that we can conclude which number is ideal for our application. For this matter we use the previous benchmark with the jump $\chi=5$, the discretizations in first order form  with $p=3$ spatial finite elements and dG(2) in time and choose different numbers of smoothing steps $J_{\max}=2,4,6$. The results can be seen in Table \ref{Tab:Steps}. We observe that as expected the number of required GMRES iteration decreases with higher number of smoothing steps. However this also leads to more computational work on each grid layer of the V-cycle multigrid preconditioner, thus increasing the overall wall clock time. A balance between strong and fast smoothing is mostly achieved by choosing $J_{\max}=4$, although there are cases where less or more smoothing steps, resulting from different discretization or refinement orders, might deliver better results in the sense of computational cost. 

\newpage

\begin{center}

\begin{table}
\centering
\begin{tabular}{|c||>{\centering\arraybackslash}p{1.cm}|c|c|c|c|c|c||c|c|>{\centering\arraybackslash}p{0.6cm}|c|>{\centering\arraybackslash}p{0.6cm}|c|>{\centering\arraybackslash}p{0.6cm}|}
\hline
\multicolumn{15}{|c|}{First Order Form} \\
\hline

& \multicolumn{7}{c||}{$\mathbb{Q}_3^{\text{disc}}$, dG(2)}
& \multicolumn{7}{c|}{$\mathbb{Q}_4^{\text{disc}}$, dG(3)} \\
\hline

\multirow{2}{*}{ref} & \multirow{2}{*}{DOF}
& \multicolumn{2}{c|}{$\tau=0.1$} 
& \multicolumn{2}{c|}{$\tau=0.05$} 
& \multicolumn{2}{c||}{$\tau=0.025$}
& \multirow{2}{*}{DOF}
& \multicolumn{2}{c|}{$\tau=0.1$} 
& \multicolumn{2}{c|}{$\tau=0.05$} 
& \multicolumn{2}{c|}{$\tau=0.025$} \\
\hhline{|~||~|-|-|-|-|-|-||~|-|-|-|-|-|-|}

 & 
& $\chi_1$ & $\chi_2$ & $\chi_1$ & $\chi_2$ & $\chi_1$ & $\chi_2$
& 
& $\chi_1$ & $\chi_2$ & $\chi_1$ & $\chi_2$ & $\chi_1$ & $\chi_2$ \\
\hline

1 & 24576 & 3.6 & 5.1 & 3.1 & 4.4 & 2.9 & 4.2 & 65536 & 5.9 & 9.8 & 5.6 & 8.7 & 5.3 & 7.9\\
2 & 98304 & 3.4 & 4.6 & 3.0 & 4.1 & 2.9 & 4.1 & 262144 & 5.9 & 9.7 & 5.5 & 8.6 & 5.3 & 7.7\\
3 & 393216 & 3.4 & 4.2 & 2.9 & 3.8 & 2.8 & 3.8 & 1048576 & 5.8 & 9.5 & 5.5 & 8.5 & 5.3 & 7.4\\
4 & 1572864 & 3.3 & 3.8 & 2.8 & 3.7 & 2.8 & 3.6 & 4194304 & 5.7 & 9.4 & 5.4 & 8.4 & 5.2 & 7.2\\
\hline
\end{tabular}

\vspace{0.5em}

\begin{tabular}{|c||>{\centering\arraybackslash}p{1.cm}|c|c|c|c|c|c||c|c|>{\centering\arraybackslash}p{0.6cm}|c|>{\centering\arraybackslash}p{0.6cm}|c|>{\centering\arraybackslash}p{0.6cm}|}
\hline
\multicolumn{15}{|c|}{Second Order Form \cite{ABMS23} } \\
\hline

& \multicolumn{7}{c||}{$\mathbb{Q}_3^{\text{disc}}$/$\mathbb{P}_2^{\text{disc}}$, dG(2)}
& \multicolumn{7}{c|}{$\mathbb{Q}_4^{\text{disc}}$/$\mathbb{P}_3^{\text{disc}}$, dG(3)} \\
\hline

\multirow{2}{*}{ref} & \multirow{2}{*}{DOF} 
& \multicolumn{2}{c|}{$\tau=0.1$} 
& \multicolumn{2}{c|}{$\tau=0.05$} 
& \multicolumn{2}{c||}{$\tau=0.025$}
& \multirow{2}{*}{DOF}
& \multicolumn{2}{c|}{$\tau=0.1$} 
& \multicolumn{2}{c|}{$\tau=0.05$} 
& \multicolumn{2}{c|}{$\tau=0.025$} \\
\hhline{|~||~|-|-|-|-|-|-||~|-|-|-|-|-|-|}

 & 
& $\chi_1$ & $\chi_2$ & $\chi_1$ & $\chi_2$ & $\chi_1$ & $\chi_2$
& 
& $\chi_1$ & $\chi_2$ & $\chi_1$ & $\chi_2$ & $\chi_1$ & $\chi_2$ \\
\hline

1 & 8790 & 4.1 & 9.5 & 3.9 & 9.2 & 3.8 & 9.0 & 20744 & 7.3 & 16.2 & 6.8 & 15.5 & 6.5 & 15.2\\
2 & 34854 & 3.9 & 8.9 & 3.8 & 8.9 & 3.7 & 8.9 & 82440 & 7.1 & 15.8 & 6.6 & 15.3 & 6.3 & 15.1\\
3 & 138822 & 3.9 & 8.8 & 3.7 & 8.7 & 3.7 & 8.8 & 328712 & 7.0 & 15.7 & 6.4 & 15.2 & 6.2 & 15.1\\
4 & 554118 & 3.8 & 8.9 & 3.7 & 8.7 & 3.6 & 8.6 & 1312776 & 6.8 & 15.5 & 6.3 & 15.1 & 6.2 & 15.0\\
\hline
\end{tabular}

\caption{Average number of GMRES-iterations per time step $\eta_{\text{GMRES}}$ with coefficient factors $\chi_1=5$ and $\chi_2=50$.}
\label{Tab:GMRES}
\end{table}

\begin{table}
\begin{tabular}{|c||>{\centering\arraybackslash}p{1.cm}|cc|cc|cc|}
\hline
& \multicolumn{7}{c|}{$\mathbb{Q}_2^{\text{disc}}$, dG(1)} \\
\hline
\multirow{2}{*}{ref} & \multirow{2}{*}{DOF}
& \multicolumn{2}{c|}{$J_{\max}=2$}
& \multicolumn{2}{c|}{$J_{\max}=4$}
& \multicolumn{2}{c|}{$J_{\max}=6$} \\
\hhline{|~||~|-|-|-|-|-|-|}
&
& $\eta_\text{GMRES}$ & $t_\text{wall}[s]$
& $\eta_\text{GMRES}$ & $t_\text{wall}[s]$
& $\eta_\text{GMRES}$ & $t_\text{wall}[s]$ \\
\hline
1 & 9216 & 2.8 & 93 & 1.9 & 124 & 1.7 & 176 \\
2 & 36864 & 2.6 & 196 & 1.8 & 231 & 1.6 & 287 \\
3 & 147456 & 2.5 & 348 & 1.8 & 358 & 1.6 & 404 \\
4 & 589824 & 2.5 & 617 & 1.7 & 592 & 1.6 & 698 \\
\hline
\end{tabular}

\vspace{0.5em}

\begin{tabular}{|c||>{\centering\arraybackslash}p{1.cm}|cc|cc|cc|}
\hline
& \multicolumn{7}{c|}{$\mathbb{Q}_3^{\text{disc}}$, dG(2)} \\
\hline
\multirow{2}{*}{ref} & \multirow{2}{*}{DOF}
& \multicolumn{2}{c|}{$J_{\max}=2$}
& \multicolumn{2}{c|}{$J_{\max}=4$}
& \multicolumn{2}{c|}{$J_{\max}=6$} \\
\hhline{|~||~|-|-|-|-|-|-|}
&
& $\eta_\text{GMRES}$ & $t_\text{wall}[s]$
& $\eta_\text{GMRES}$ & $t_\text{wall}[s]$
& $\eta_\text{GMRES}$ & $t_\text{wall}[s]$ \\
\hline
1 & 24576 & 6.8 & 406 & 3.1 & 381 & 2.7 & 422 \\
2 & 98304 & 6.7 & 797 & 3.0 & 615 & 2.5 & 691 \\ 
3 & 393216 & 6.6 & 1325 & 2.9 & 1181 & 2.3 & 1230 \\
4 & 1572864 & 6.6 & 2251 & 2.8 & 1943 & 2.2 & 1962 \\
\hline
\end{tabular}
\caption{Average number of GMRES-iterations per time step $\eta_\text{GMRES}$ and wall clock time $t_\text{wall}$ for different choices of number of smoothing steps $J_{\max}$.}
\label{Tab:Steps}
\end{table}
\end{center}

\newpage

\section{Summary and outlook}
\label{Sec:SumOut}

In this work we presented and analyzed the space-time finite element discretization of the coupled hyperbolic-parabolic system \eqref{Eq:Biot} of poro- or thermoelasticity written as a first order system with additional variables. The time  discretization uses the discontinuous Galerkin method. The space discretization is based on finite element spaces with discontinuous approximation of all variables. Well-posedness of the discrete problems is ensured. For efficiently solving the arising algebraic systems with complex block structure in the case of increasing polynomial degrees of the time discretization a geometric multigrid preconditioner with a local Vanka smoother on patches of finite elements is proposed and studied. The overall approach is evaluated by numerical experiments, one of which is considering a two-dimensional problem with heterogeneous material. The benchmark problem of Subsec.~\ref{Subsec:CompEff} deserves further studies. In particular, soft materials with a dominating impact of the hyperbolic equation \eqref{Eq:Biot_1} to the overall system  \eqref{Eq:Biot} need to be studied as well. The definition of the goal quantities of the proposed benchmark might be reconsidered and revised with regard to either an improved choice of such quantities or their computation with higher rate of convergence. This evaluation remains as a work for the future. Moreover, developing a smoother for the geometric multigrid preconditioner that exploits the block structure (induced by the discontinuous Galerkin time discretization) is further of interest. Regarding computational efficiency and parallel scalability, a matrix-free implementation of space-time finite element method is also of great interest to reduce memory access time. Such techniques are under current investigation. This also remains as a work for the future.

\section*{Acknowledgements}

Computational resources (HPC-cluster HSUper) have been provided by the project hpc.bw, funded by dtec.bw — Digitalization and Technology Research Center of the Bundeswehr.

\end{document}